\documentclass[10pt]{amsart}

\usepackage{amsmath,amssymb,amsthm,amsfonts}
\usepackage{mathrsfs}
\usepackage{colonequals}
\usepackage{booktabs}
\usepackage[hidelinks]{hyperref}
\usepackage{xcolor}
\usepackage{ragged2e}
\usepackage{tikz}
\usepackage{caption}
\usepackage{a4wide}
\usepackage{subcaption}
\usepackage{float}
\usetikzlibrary{positioning}

\numberwithin{equation}{section}

\newtheorem{theorem}{Theorem}[section]
\newtheorem{lemma}[theorem]{Lemma}
\newtheorem{proposition}[theorem]{Proposition}
\newtheorem{corollary}[theorem]{Corollary}

\theoremstyle{definition}
\newtheorem{example}[theorem]{Example}
\newtheorem{definition}[theorem]{Definition}
\newtheorem{remark}[theorem]{Remark}

\DeclareMathOperator{\GL}{GL}

\DeclareMathOperator{\Des}{Des}

\DeclareMathOperator{\supp}{supp}
\DeclareMathOperator{\Prim}{Prim}
\newcommand{\C}{\mathbb{C}} 
\newcommand{\flag}{F\ell}
\DeclareMathOperator{\Cone}{Cone}

\newcommand{\dyn}[1]{{\textsf{#1}}}

\definecolor{MAGENTA}{rgb}{1,0,1}

\hypersetup{colorlinks}
\hypersetup{
	unicode=false,          % non-Latin characters in Acrobat’s bookmarks
	pdftoolbar=true,        % show Acrobat’s toolbar?
	pdfmenubar=true,        % show Acrobat’s menu?
	pdffitwindow=false,     % window fit to page when opened
	pdfstartview={FitH},    % fits the width of the page to the window
	pdfnewwindow=true,      % links in new PDF window
	colorlinks=true,       % false: boxed links; true: colored links
	linkcolor=blue,          % color of internal links (change box color with linkbordercolor)
	citecolor=red,        % color of links to bibliography
	filecolor=violet,      % color of file links
	urlcolor=violet       % color of external links
}

\author{Inseo Kim}
\address[Inseo Kim]{Department of Mathematics,
	Chungbuk National University,
	Cheongju 28644, Republic of Korea}
\email{inseo.kim@chungbuk.ac.kr}

\author{Eunjeong Lee}
\address[Eunjeong Lee]{Department of Mathematics,
	Chungbuk National University,
	Cheongju 28644, Republic of Korea}
\email{eunjeong.lee@chungbuk.ac.kr}

\title[Smooth toric Schubert varieties in partial flag varieties of type $\dyn A$]{Smooth toric Schubert varieties in \\ partial flag varieties of type $\dyn A$}
\date{\today}

\subjclass[2020]{Primary 14M15; Secondary 14M25}%
\keywords{Toric varieties, Schubert varieties, generalized Bott manifolds}

\begin{document}
\begin{abstract}
Let $G=\mathrm{GL}_{n+1}(\mathbb C)$ and let $T$ be its diagonal
torus. For $I\subseteq[n]=\{1,\ldots,n\}$, let $G/P_I$ be the
partial flag variety parametrizing flags of subspaces of
$\mathbb C^{n+1}$ whose dimensions are the elements of $I$.
A Schubert variety $X_w^I\subseteq G/P_I$ is \emph{toric} if
the induced $T$-action has a dense orbit. We study the fans
and smoothness of these varieties.	
For each permutation~$w$ defining a toric Schubert variety,
we use the directed graph $\mathcal G_w$ associated with a
reduced expression of $w$ to describe the primitive ray
generators of every maximal cone in the fan of $X_w^I$.
For $I'=I\cup\{h\}$ with $h\in[n]\setminus I$, we determine
when the refinement induced by $X_w^{I'}\to X_w^I$ introduces
a new ray. When $X_w^I$ is smooth, we show that it is a
generalized Bott manifold, determine the combinatorial type
of its moment polytope, and describe the primitive collections
and their relations in terms of $\mathcal G_w$.
\end{abstract}

\maketitle

%%%
\section{Introduction}
Let $G$ be a connected reductive algebraic group over $\mathbb C$,
and fix a maximal torus $T$ contained in a Borel subgroup $B$.
For a standard parabolic subgroup $P\supseteq B$, the partial
flag variety $G/P$ is a smooth projective homogeneous variety.
Let $W$ be the Weyl group of $G$, let $W_P$ be the Weyl group of $P$,
and let $W^P$ denote the set of minimal-length representatives
of the cosets in $W/W_P$.
Under the left action of $T$, the fixed points of $G/P$ are
precisely the points $wP$ with $w\in W^P$.
For each $w\in W^{P}$, the corresponding \emph{Schubert cell} and \emph{Schubert variety} are respectively
\[
\mathring X_w^P=BwP/P
\qquad\text{and}\qquad
X_w^P=\overline{\mathring X_w^P}\subset G/P.
\]

A Schubert variety is called \emph{toric} if the induced $T$-action has a dense orbit. 
In this case, we regard $X_w^P$ as a toric variety under the effective quotient of $T$.
For $w\in W^P$, the variety $X_w^P$ is toric if and only if
every reduced expression for $w$ consists of distinct simple
reflections \cite{GH_24,CNS26}. For the full flag case, see
also \cite{Karu13Schubert}. When $X_w^B$ is toric, the Cartan
matrix and a reduced expression for $w$ determine the primitive
ray generators of its fan
\cite{GK94Bott,LMP_torus_orbit_closures_book_chapter}
(see Theorem~\ref{ray vector B}).

We study toric Schubert varieties in partial flag varieties
of type~$\dyn A$. In type~$\dyn A_n$, the standard parabolic
subgroups are indexed by subsets $I\subseteq[n]=\{1,\ldots,n\}$.
We write $P_I$ for the subgroup corresponding to $I$ and set
$X_w^I=X_w^{P_I}$ for $w\in W^{P_I}$.
Here, $I$ records the dimensions of the subspaces in the partial
flag, so $P_{[n]}=B$ (see Section~\ref{sec_preliminaries}).

We call a permutation $w$ \emph{toric} if it has a reduced
expression $w=s_{i_1}\cdots s_{i_m}$ with distinct simple
reflections. Following \cite[Definition~14]{LMP_directed_Dynkin},
we associate to $w$ a directed graph $\mathcal G_w$ with vertex
set $\supp(w)=\{i_1,\ldots,i_m\}$. For $a,b\in\supp(w)$ with
$|a-b|=1$, we draw an arrow $a\to b$ if $s_a$ occurs after $s_b$
in the reduced expression. For example, 
\[
w=s_1s_2s_4s_3\in\mathfrak S_5
\qquad\rightsquigarrow\qquad
\mathcal G_w:\quad 1\leftarrow2\leftarrow3\to4.
\]
It records the same adjacency data as the
graph of \cite{CNS26}, after relabeling the vertices and reversing all
arrows (see Remark~\ref{rmk_compare_graphs}).

Our first result is an explicit description of the primitive ray generators of 
every maximal cone in the fan of $X_w^I$ (see Theorem~\ref{thm:direct-primary-rays}).
For Schubert varieties of type~$\dyn A$, rational smoothness
is equivalent to smoothness by Peterson's theorem \cite{CK03}.
Since a toric variety is rationally smooth if and only if its
fan is simplicial \cite[Theorem~11.4.8]{CLS11}, counting these generators yields an explicit smoothness criterion
in terms of $\mathcal G_w$
(see Corollary~\ref{smoothness criterion explicit}).
In type~$\dyn A$, this criterion agrees with \cite[Corollary~6.12]{CNS26} (see Remark~\ref{rmk:comparison-CNS}).

We also study how the fan changes when $I$ is enlarged to
$I'=I\cup\{h\}$. The induced morphism
$X_w^{I'}\to X_w^I$ is a proper birational toric morphism, and we
determine exactly when its fan refinement introduces a new ray.
Write $C_e^I$ for the maximal cone in the fan of $X_w^I$ corresponding to the fixed point $eP_I$.

\begin{theorem}[{see Theorem~\ref{thm:parabolic-enlargement}}]
	\label{thm:intro-enlargement}
	Let $w\in W^{P_I}$ be toric, let
	$h\in[n]\setminus I$, and put $I'=I\cup\{h\}$.
	Then $w\in W^{P_{I'}}$, and the fan of $X_w^{I'}$ refines
	the fan of $X_w^I$.
	If $h\notin\supp(w)$, the induced morphism is an isomorphism.
	If $h\in\supp(w)$ and $X_w^I$ is smooth, the refinement is
	the star subdivision at a face of $C_e^I$, and the induced
	morphism is the blowup along the corresponding smooth
	torus-orbit closure containing $eP_I$. 
\end{theorem}

Richmond and Slofstra show that a smooth Schubert variety of finite type
is an iterated bundle with smooth Grassmannian Schubert fibers
\cite[Corollary~3.7]{RS16}. 
In our setting, the elements indexing these fibers occur as
factors in a length-additive factorization of $w$. Since $w$
is toric, the simple reflections in each factor are distinct.
Thus each fiber is a smooth toric Grassmannian Schubert variety
of type~$\dyn A$ and hence a projective space
by \cite[Corollary~3.5]{KimLee24}.
In Section~\ref{sec_generalized_Bott}, we show that if $X_w^I$
is smooth and toric, then the primitive collections of its fan
are pairwise disjoint. Batyrev's criterion
\cite[Corollary~4.4]{Bat91} then implies that $X_w^I$ is a
generalized Bott manifold
(see Proposition~\ref{prop:known-generalized-bott-structure}).

For a Coxeter element $w\in W^{P_I}$ with $X_w^I$ smooth,
delete from $\mathcal G_w$ every arrow whose head belongs to $I$.
The resulting graph, called the \emph{parabolic forest}
$\mathcal H_w^I$, is a disjoint union of directed paths.
Let $\mathscr C_w^I$ be its set of components.
For the example $w=s_1s_2s_4s_3$ above and $I=\{3,4\}$,
\[
\mathcal H_w^I:\qquad (1 \leftarrow 2 \leftarrow 3)\sqcup\{4\}.
\]
These components determine the primitive collections of the fan of
$X_w^I$. 
We use the vectors $\mathbf v_a$ and $\mathbf w_a$ of
Theorem~\ref{ray vector B}, which are the primitive ray generators
of the fan of $X_w^{[n]}\subset G/B$.
\begin{corollary}[{see Theorem~\ref{generalized Bott structure in smooth case},
		Proposition~\ref{prop:known-generalized-bott-structure},
		and Corollary~\ref{cor:primitive-collections-relations}}]
Let $w\in W^{P_I}$ be a Coxeter element and suppose that $X_w^I$ is
smooth. Then $X_w^I$ is a generalized Bott manifold, and a moment
polytope of~$X_w^I$ is combinatorially equivalent to
\[
\prod_{C\in\mathscr C_w^I}\Delta^{|C|},
\]
where $\Delta^d$ denotes a $d$-simplex and $|C|$ is the number of
vertices of $C$.
	Moreover, the primitive collections of the fan of $X_w^I$ are exactly the sets
	$\mathcal P_C=\{\mathbf w_{c_0},\ldots,\mathbf w_{c_r},\mathbf v_{c_r}\}$,
	one for each connected component $C=(c_0\to\cdots\to c_r)$ of $\mathcal H_w^I$.
	The primitive relation associated with $\mathcal P_C$ is
	\[
	\sum_{\mathbf u\in\mathcal P_C}\mathbf u = \sum_{b\to c_0}
	\left( \sum_{j=1}^{s_b}\mathbf w_{d_{b,j}} 
	+\mathbf v_{d_{b,s_b}}\right).
	\]
	The outer sum runs over the arrows $b\to c_0$ of $\mathcal G_w$.
	For each such $b$, let $b=d_{b,0}\to\cdots\to d_{b,s_b}$ be the path
	in $\mathcal H_w^I$ from $b$ to the terminal vertex of its component.
	Empty sums are zero.
\end{corollary}
For $w=s_1s_2s_4s_3$ and $I=\{3,4\}$, there are two components
$3\to2\to1$ and $\{4\}$ of $\mathcal H_w^I$.
Thus a moment polytope is combinatorially equivalent to $\Delta^3\times\Delta^1$.
Moreover, the primitive
collections are $\{\mathbf w_3,\mathbf w_2,\mathbf w_1,\mathbf v_1\}$ and $\{\mathbf w_4,\mathbf v_4\}$.
Their primitive relations are, respectively, 
$\mathbf w_3+\mathbf w_2+\mathbf w_1+\mathbf v_1=0$ and 
$\mathbf w_4+\mathbf v_4 =\mathbf w_2+\mathbf w_1+\mathbf v_1$.

\bigskip 

The paper is organized as follows. 
In Section~\ref{sec_preliminaries}, we recall the description of the fan of
$X_w^{[n]}\subset G/B$ and its relation to the fan of
$X_w^I\subset G/P_I$.
Section~\ref{sec_directed_path_graphps} uses the graph $\mathcal G_w$
to describe the fibers of the projection $[e,w]\to W/W_{P_I}$.
Section~\ref{sec_fan_structure} determines the primitive ray
generators of the maximal cones in the fan of $X_w^I$, derives the
smoothness criterion, and describes how the fan changes 
when $I$ is enlarged by one element. 
Section~\ref{sec_generalized_Bott} describes the generalized Bott
structure and computes the primitive relations and the coordinates
of the ray generators in the smooth case.

\subsection*{Acknowledgments}
This paper is based on and extends the results of the first author's master's thesis  \cite{Kim26}. 
The authors are grateful to Mikiya Masuda and Seonjeong Park for many stimulating discussions. 

Kim was supported by the National Research Foundation of Korea (NRF) grant funded by the Korea government (MSIT) (No.\ RS-2024-00462012). 
This work was supported by the National Research Foundation of Korea (NRF) grant funded by the Korea government (MSIT) (No.\ RS-2026-25490065) and POSCO Science Fellowship of the POSCO TJ Park Foundation. 

\subsection*{Author Contributions}
Both authors contributed equally to this work.

\subsection*{Declaration on the Use of AI Tools}
The authors used ChatGPT (OpenAI) to assist with language editing. The mathematical results and the essential arguments of the proofs were developed by the authors. The authors take full responsibility for the manuscript.  

%%%
\section{Partial flag varieties and Schubert varieties}\label{sec_preliminaries}

Let $G = \GL_{n+1}(\mathbb{C})$, let $B \subset G$ be the subgroup of invertible upper triangular matrices, and let $T \subset B$ be the subgroup of invertible diagonal matrices. We denote by $\Phi^+$ the set of positive roots and by $\Delta = \{\alpha_1,\dots,\alpha_{n}\}$ the set of simple roots. 

Throughout, assume $n\geq2$, unless otherwise specified. For $r\geq1$, write
$[r]=\{1,\ldots,r\}$. For integers $r,s$, write
$[r,s]=\{t\in\mathbb Z\mid r\leq t\leq s\}$, with $[r,s]=\varnothing$
when $r>s$. We identify the Weyl group
$W=N_G(T)/T$ with~$\mathfrak S_{n+1}$. For $i\in[n]$, let
$s_i=s_{\alpha_i}=(i,i+1)$ be the simple reflection corresponding to
$\alpha_i=e_i-e_{i+1}$.

For each $w \in \mathfrak{S}_{n+1}$, define its \emph{right descent set} $\Des_R(w)$ as follows:
\[
	\Des_R(w) \colonequals \{s_i \mid w s_i \leq w\}. 
\]
Here, we write $\leq$ for the Bruhat order on $W$. 

There is a bijection between the set of parabolic subgroups of $G$ containing $B$ and the subsets of $[n]$. 
More precisely, let $I = \{d_1, d_2,\dots,d_k\} \subset [n]$ with $d_1 < d_2 < \dots < d_k$. For nonempty $I$, the corresponding parabolic subgroup $P_I$ consists of the invertible block upper triangular matrices whose diagonal blocks have sizes $d_1, d_2-d_1,\dots,d_k-d_{k-1}, (n+1)-d_k$. For $I=\varnothing$, set $P_I=G$.

Let $E_{i,j}$ denote the $(n+1)\times (n+1)$ matrix whose $(i,j)$-entry is
$1$ and whose other entries are all $0$.
For a root $\alpha=e_i-e_j$, let
\[
U_\alpha
\colonequals
\{I_{n+1}+tE_{i,j}\mid t\in\mathbb{C}\}
\]
denote the corresponding root subgroup, where $I_{n+1}$ is the identity matrix of size $n+1$. For $P=P_I$, we set 
\[
S_P \colonequals \{ \alpha \in \Delta \mid U_{-\alpha} \subset P\} = \{\alpha_i \mid i \notin I\}, \quad W_P \colonequals \langle s_{\alpha} \mid \alpha \in S_P \rangle.
\] 

\begin{remark}
Our indexing set $I$ records the dimensions retained in the partial
flag. Consequently, $W_{P_I}=\langle s_j\mid j\notin I\rangle$.
Some references instead index this parabolic subgroup by
$[n]\setminus I$. When $P=P_I$ is fixed, we abbreviate $W_{P_I}$ to
$W_P$.
\end{remark}

For $I=\{d_1<\cdots<d_k\}\subseteq[n]$, the partial flag variety
$G/P_I$ is naturally identified with 
\[
G/P_I = \flag_I(\C^{n+1}) \colonequals \{
(V_1 \subset V_2 \subset \cdots \subset V_k \subset \mathbb{C}^{n+1}) 
\mid \dim_{\C}V_j=d_j
\text{ for }1\leq j\leq k
\}.
\]

The action of $T$ on $G/P$ by left multiplication has fixed
points indexed by $W/W_P$. Let $W^P$ denote the set of
minimal-length representatives of the cosets in $W/W_P$.
For $P=P_I$, we have
\[
W^{P_I} = \{ w \in \mathfrak{S}_{n+1} \mid \Des_R(w) \subset \{ s_i \mid i \in I\} \}. 
\]
 
Every element $w\in\mathfrak S_{n+1}$ can be written as a product of
simple reflections $w = s_{i_1}s_{i_2}\cdots s_{i_m}$.
If $m$ is minimal among all such expressions, then 
$m=\ell(w)$ is the \emph{length} of $w$, and the expression $w = s_{i_1}s_{i_2}\cdots s_{i_m}$ is called \emph{reduced}. 

\begin{definition}
	Let $I\subset[n]$ and $w \in W^{P_I}$. We call the Schubert variety $X_w^I\subset G/P_I$ \emph{toric} if the induced $T$-action has a dense orbit. 
	In this case, we also call $w$ \emph{toric}. 
\end{definition}

\begin{theorem}[{\cite[Corollary~4.12]{GH_24},
\cite[Proposition~4.5]{CNS26}; for the full flag case, see also
\cite[Theorem~4]{Karu13Schubert}}]\label{thm_toric_word}
Let $I\subset[n]$ and $w\in W^{P_I}$.
The following statements are equivalent.
\begin{enumerate}
\item $X^I_w$ is a toric Schubert variety with respect to the induced $T$-action.
\item Every reduced decomposition of $w$ consists of distinct simple reflections.
\end{enumerate}
\end{theorem}

\begin{theorem}[{\cite[\S3.7]{GK94Bott}},
{\cite[Theorem~4.23]{LMP_torus_orbit_closures_book_chapter}}] \label{ray vector B}
	Let $w\in W$ be a toric permutation, and fix a reduced expression $w=s_{i_1}\cdots s_{i_m}$. Let
	$e_1,\ldots,e_m$ be the standard basis of $\mathbb Z^m$.
	For each $1\le j\le m$, define
	\[
	\begin{split}
	\mathbf v_{i_j} &=e_j, \\
	\mathbf w_{i_j} &= -e_j + \sum_{j<q\le m} (-c_{i_q,i_j}) e_q.
	\end{split}
	\]
	Here, $c_{i,j}$ denotes the $(i,j)$-entry of the Cartan matrix of $G$. 
	Then the fan of the toric Schubert variety $X_w^{[n]}$ in $G/B$ is
	isomorphic to the fan in $\mathbb R^m$ whose primitive ray generators are
	\[
	\mathbf v_{i_1},\ldots,\mathbf v_{i_m},
	\mathbf w_{i_1},\ldots,\mathbf w_{i_m}.
	\]
	More precisely, the columns of the following matrix are the primitive ray generators.
	\[
	\left[
	\begin{array}{cccc|cccc}
		1 & 0 & \cdots & 0 & -1 & 0 & \cdots & 0 \\
		0 & 1 & \cdots & 0 & -c_{i_2,i_1} & -1 & \cdots & 0 \\
		\vdots & \vdots & \ddots & \vdots & \vdots & \vdots & \ddots & \vdots \\
		0 & 0 & \cdots & 1 & -c_{i_m,i_1} & -c_{i_m,i_2} & \cdots & -1
	\end{array}
	\right]
	=
	\left[
	\mathbf v_{i_1}\ \mathbf v_{i_2}\ \cdots\ \mathbf v_{i_m}
	\ \middle|\
	\mathbf w_{i_1}\ \mathbf w_{i_2}\ \cdots\ \mathbf w_{i_m}
	\right].
	\]
	For each subset $A\subset \{i_1,\ldots,i_m\}$, let $w_A$ 
	be the subword of $w$ whose set of simple reflection indices is $A$. Then the maximal cone
	$C^{[n]}_{w_A}$ corresponding to $w_A$ is
	\[
	C^{[n]}_{w_A} = 
	\Cone\left(
	\{\mathbf v_a\mid a\in \{i_1,\ldots,i_m\}\setminus A\}
	\cup
	\{\mathbf w_a\mid a\in A\}
	\right).
	\]
\end{theorem}

Note that in type $\dyn{A}$, the Cartan integers are given by 
\[
c_{i,j} =
\begin{cases}
	2 & \text{if } i = j, \\
	-1 & \text{if } |i - j| = 1, \\
	0 & \text{otherwise}.
\end{cases}
\]

\begin{example}
	\begin{enumerate}
		
		\item Let $w=s_2s_1$. The ray generators are the columns of the following matrix 
		\[
			\left[
		I_2
		\ \middle|\
		\begin{array}{cc}
			-1&0\\
			1&-1
		\end{array}
		\right]
		=
		\left[
		\mathbf v_2\ 
		\mathbf v_1
		\ \middle|\
		\mathbf w_2\ 
		\mathbf w_1
		\right]
		.	
		\]
		Here, $\mathbf {w}_2$ is $(-1,1)$ since $c_{i_2,i_1} = c_{1,2} = -1$. 
		The corresponding fan has four maximal cones: 		
		\begin{center}
			
			\begin{tabular}{llc}
				\toprule
				$A$ & $w_A$ & $C^{[n]}_{w_A}$ \\
				\midrule
				$\varnothing$
				& $e$
				& $\Cone(\mathbf v_2,\mathbf v_1)$ \\
				
				$\{2\}$
				& $s_2$
				& $\Cone(\mathbf w_2,\mathbf v_1)$ \\
				
				$\{1\}$
				& $s_1$
				& $\Cone(\mathbf v_2,\mathbf w_1)$ \\
				
				$\{1,2\}$
				& $s_2s_1$
				& $\Cone(\mathbf w_2,\mathbf w_1)$ \\
				\bottomrule
			\end{tabular}
		\end{center}
		
		\item Let $w=s_1s_3$. Then
		\[
		\left[
		I_2
		\ \middle|\
		\begin{array}{cc}
			-1&0\\
			0&-1
		\end{array}
		\right]
		=
		\left[
		\mathbf v_1\ 
		\mathbf v_3
		\ \middle|\
		\mathbf w_1\ 
		\mathbf w_3
		\right]
		.	
		\]
		Its fan has four maximal cones: 
		
		\begin{center}
			
			\begin{tabular}{llc}
				\toprule
				$A$ & $w_A$ & $C^{[n]}_{w_A}$ \\
				\midrule
				$\varnothing$
				& $e$
				& $\Cone(\mathbf v_1,\mathbf v_3)$ \\
				
				$\{1\}$
				& $s_1$
				& $\Cone(\mathbf w_1,\mathbf v_3)$ \\
				
				$\{3\}$
				& $s_3$
				& $\Cone(\mathbf v_1,\mathbf w_3)$ \\
				
				$\{1,3\}$
				& $s_1s_3$
				& $\Cone(\mathbf w_1,\mathbf w_3)$ \\
				\bottomrule
			\end{tabular}
		\end{center}
			\end{enumerate}
\end{example}
		
\begin{example}\label{example_cone_in_full_flag_1254376}
		Let $w=s_1s_2s_5s_4s_3s_7s_6$. The primitive ray generators are 
		\[
		\begin{split}
		&\left[
		I_7
		\ \middle|\
		\begin{array}{ccccccc}
			-1&0&0&0&0&0&0\\
			1&-1&0&0&0&0&0\\
			0&0&-1&0&0&0&0\\
			0&0& 1&-1&0&0&0\\
			0&1& 0& 1&-1&0&0\\
			0&0& 0& 0&0&-1&0\\
			0&0& 1& 0&0& 1&-1
		\end{array}
		\right] \\
		& \qquad =
		\left[
		\mathbf v_1\ 
		\mathbf v_2\ 
		\mathbf v_5\ 
		\mathbf v_4\ 
		\mathbf v_3\ 
		\mathbf v_7\ 
		\mathbf v_6
		\ \middle|\
		\mathbf w_1\ 
		\mathbf w_2\ 
		\mathbf w_5\ 
		\mathbf w_4\ 
		\mathbf w_3\ 
		\mathbf w_7\ 
		\mathbf w_6
		\right].
		\end{split} 
		\]
		The following table lists six of the $2^7$ maximal cones. 
		\begin{center}
		
			\begin{tabular}{llc}
				\toprule
				$A$ & $w_A$ & $C^{[n]}_{w_A}$ \\
				\midrule
				
				$\varnothing$
				& $e$
				& $\Cone(
				\mathbf v_1,\mathbf v_2,\mathbf v_3,\mathbf v_4,
				\mathbf v_5,\mathbf v_6,\mathbf v_7)$ \\
				
				$\{1\}$
				& $s_1$
				& $\Cone(
				\mathbf w_1,\mathbf v_2,\mathbf v_3,\mathbf v_4,
				\mathbf v_5,\mathbf v_6,\mathbf v_7)$ \\
				
				$\{5\}$
				& $s_5$
				& $\Cone(
				\mathbf v_1,\mathbf v_2,\mathbf v_3,\mathbf v_4,
				\mathbf w_5,\mathbf v_6,\mathbf v_7)$ \\
				
				$\{1,5\}$
				& $s_1s_5$
				& $\Cone(
				\mathbf w_1,\mathbf v_2,\mathbf v_3,\mathbf v_4,
				\mathbf w_5,\mathbf v_6,\mathbf v_7)$ \\
				
				$\{ 4,5,6\}$ 
				& $s_5 s_4 s_6$ 
				& $\Cone(
				\mathbf v_1, \mathbf v_2, \mathbf v_3, \mathbf w_4, \mathbf w_5, \mathbf w_6, \mathbf v_7)$ \\
				
				$\{1,4,5,6\}$ 
				& $s_1 s_5 s_4 s_6$ 
				& $\Cone(
				\mathbf w_1, \mathbf v_2, \mathbf v_3, \mathbf w_4, \mathbf w_5, \mathbf w_6, \mathbf v_7)$ \\
				
				\bottomrule
			\end{tabular}
		\end{center}

\end{example}

\begin{definition}
	Let $W$ be the Weyl group of $G$. We say that $w \in W$ is a \emph{Coxeter element} if it is a product of all simple reflections, each occurring exactly once. In other words, $w$ is toric of length $n$. 
\end{definition}

\begin{proposition}[{cf.~\cite[Lemma~4.8]{RS16}}]\label{prop_product}
	Let $I\subset[n]$ and let $w\in W^{P_I}$ be a toric permutation.
	Write $\supp(w)$ for the set of indices of the simple reflections
	occurring in a reduced expression of $w$, and let
	$C_1,\ldots,C_k$ be the vertex sets of the connected components
	of the Dynkin subgraph induced by $\supp(w)$.
	For each $j$, put $d_j=|C_j|$, let
	$r_j\colon C_j\to[d_j]$ be the order preserving bijection, and set
	$I_j=r_j(I\cap C_j)$.
	Let $u_j\in\mathfrak S_{d_j+1}$ be obtained from the subword $w_{C_j}$
	by replacing $s_a$ with $s_{r_j(a)}$.
	Then $u_j$ is a Coxeter element and belongs to $W^{P_{I_j}}$, and
	there is an isomorphism of toric varieties
	\[
	X_w^I\cong\prod_{j=1}^k X_{u_j}^{I_j}.
	\]
	The $j$th factor is taken in the partial flag variety of
	$\GL_{d_j+1}(\mathbb C)$ indexed by $I_j$.
	The empty product is a point.
\end{proposition}
\begin{proof}
	Let $L$ be the standard Levi subgroup with simple roots indexed by
	$\supp(w)$, and put $Q=L\cap P_I$.
	By \cite[Lemma~4.8]{RS16}, the inclusion $L/Q\hookrightarrow G/P_I$
	identifies $X_w^I$ with the Schubert variety indexed by $w$ in $L/Q$.
	Since the Weyl group of $Q$ is generated by
	$s_a$ for $a\in\supp(w)\setminus I$, the block decomposition of $L$
	gives
	\[
	L/Q\cong\prod_{j=1}^k \GL_{d_j+1}(\mathbb C)/P_{I_j}.
	\]
Under this identification, $w$ corresponds to $(u_1,\ldots,u_k)$.
Since lengths add across the factors, each $u_j$ is a minimal
coset representative. The Schubert cell indexed by $w$ is the
product of the cells indexed by the $u_j$. Taking closures gives
the asserted isomorphism. The block decomposition is equivariant
for the diagonal torus and identifies the effective torus with
the product of the effective tori of the factors.	
\end{proof}

Proposition~\ref{prop_product} reduces the study of toric Schubert
varieties in partial flag varieties to Coxeter elements in the
Weyl groups of the support components.
In the explicit fan calculations below, we therefore assume full
support.

For $w\in W^{P_I}$, the restriction of the projection $G/B\to G/P_I$
to $X_w^{[n]}$ is birational, since it restricts to an isomorphism
of the open Schubert cells. If $w$ is toric, this projection identifies
the dense torus orbits and hence their cocharacter lattices. We use
this identification when comparing the fans.
\begin{theorem}[{see \cite[Proposition~4.6]{CNS26};
		cf.~\cite[Proposition~3.10]{KimLee24}}]
	\label{fan in partial}
	Let $w\in W^{P_I}$ define a toric Schubert variety in $G/P_I$.
	For $v\in W^{P_I}$ with $v\leq w$, the corresponding maximal cone
	$C_v^I$ in the fan of $X_w^I$ is
	\[
	C_v^I=\bigcup_{u\in[v]}C_u^{[n]},
	\]
	where $[v] \colonequals 
	\{u\in\mathfrak S_{n+1} 	\mid u\leq w,\ uW_{P_I}=vW_{P_I}\}$.
\end{theorem}

\begin{proposition}\label{parabolic projection gives refinement}
	For $I \subset I'$, the inclusion $P_{I'} \subset P_{I}$ induces a
	projection
	\[
	\pi_{I',I} \colon G/P_{I'} \to  G/P_I.
	\]
	If $w\in W^{P_I}$ is toric, then $w\in W^{P_{I'}}$, and the fan of
	$X_w^{I'}$ is a refinement of the fan of $X_w^I$.
\end{proposition} 
\begin{proof}
	Since $W_{P_{I'}}\subset W_{P_I}$, we have $W^{P_I}\subset W^{P_{I'}}$.
	Each $W_{P_{I'}}$-coset is contained in a $W_{P_I}$-coset, so
	Theorem~\ref{fan in partial} expresses each maximal cone for $I$ as a union of
	cones for $I'$. This gives the refinement.
\end{proof}

\begin{example}[{cf.~\cite[Examples~3.8 and 3.11]{KimLee24}}]
	Let $w=s_2s_1\in \mathfrak{S}_3$ and consider $I=\{1\}\subset I'=\{1,2\}=[2]$.	
	For $I=\{1\}$, the elements $e$ and $s_2$ determine the same fixed point.
	By Theorem~\ref{fan in partial}, the corresponding maximal cone is
	\[
	C_e^{\{1\}}
	=
	C_e^{[2]}\cup C_{s_2}^{[2]}
	=
	\Cone(\mathbf v_2,\mathbf v_1)
	\cup
	\Cone(\mathbf v_1,\mathbf w_2).
	\]
	Since $\mathbf w_2+\mathbf v_2=\mathbf v_1$,
	the ray generated by $\mathbf v_1$ lies inside $\Cone(\mathbf v_2,\mathbf w_2)$, and hence
	\[
	\Cone(\mathbf v_2,\mathbf w_2)
	=
	\Cone(\mathbf v_2,\mathbf v_1)
	\cup
	\Cone(\mathbf v_1,\mathbf w_2).
	\]
	Hence the fan of $X_w^{\{1,2\}}$ is a refinement of
	the fan of $X_w^{\{1\}}$.
	The fans of $X_w^{\{1\}}$ and $X_w^{\{1,2\}}$ are shown in
	Figure~\ref{fig:refinement-example}.
	
	\begin{figure}[H]
		\centering
		
		\begin{subfigure}[t]{0.42\textwidth}
			\centering
			\begin{tikzpicture}[scale=1, >=latex]
				
				% Maximal cones
				\fill[orange!20]
				(0,0) -- (1.5,0) -- (1.5,1.5)
				-- (-1.5,1.5) -- cycle;
				
				\fill[blue!20]
				(0,0) -- (-1.5,1.5)
				-- (-1.5,-1.5) -- (0,-1.5) -- cycle;
				
				\fill[green!20]
				(0,0) -- (0,-1.5)
				-- (1.5,-1.5) -- (1.5,0) -- cycle;
				
				% Coordinate axes
				\draw[->, gray!70] (-1.65,0) -- (1.65,0);
				\draw[->, gray!70] (0,-1.65) -- (0,1.65);
				
				% Ray generators
				\draw[->, very thick]
				(0,0) -- (1.38,0)
				node[right] {$\mathbf v_2$};
				
				\draw[->, very thick]
				(0,0) -- (-1.25,1.25)
				node[above left=-1pt] {$\mathbf w_2$};
				
				\draw[->, very thick]
				(0,0) -- (0,-1.38)
				node[below right=-1pt] {$\mathbf w_1$};
				
			\end{tikzpicture}
			
			\caption{The fan of $X_w^{\{1\}}$.}
			\label{fig:fan-I}
		\end{subfigure}
		\hspace{0.08\textwidth}
		\begin{subfigure}[t]{0.42\textwidth}
			\centering
			\begin{tikzpicture}[scale=1, >=latex]
				
				% Maximal cones
				\fill[yellow!20]
				(0,0) -- (1.5,0)
				-- (1.5,1.5) -- (0,1.5) -- cycle;
				
				\fill[orange!20]
				(0,0) -- (0,1.5)
				-- (-1.5,1.5) -- cycle;
				
				\fill[blue!20]
				(0,0) -- (-1.5,1.5)
				-- (-1.5,-1.5) -- (0,-1.5) -- cycle;
				
				\fill[green!20]
				(0,0) -- (0,-1.5)
				-- (1.5,-1.5) -- (1.5,0) -- cycle;
				
				% Coordinate axes
				\draw[->, gray!70] (-1.65,0) -- (1.65,0);
				\draw[->, gray!70] (0,-1.65) -- (0,1.65);
				
				% Ray generators
				\draw[->, very thick]
				(0,0) -- (1.38,0)
				node[right] {$\mathbf v_2$};
				
				\draw[->, very thick]
				(0,0) -- (0,1.38)
				node[above right=-1pt] {$\mathbf v_1$};
				
				\draw[->, very thick]
				(0,0) -- (-1.25,1.25)
				node[above left=-1pt] {$\mathbf w_2$};
				
				\draw[->, very thick]
				(0,0) -- (0,-1.38)
				node[below right=-1pt] {$\mathbf w_1$};
				
			\end{tikzpicture}
			
			\caption{The fan of $X_w^{\{1,2\}}$.}
			\label{fig:fan-I-prime}
		\end{subfigure}
		
		\caption{The fans associated with
			$I=\{1\}\subset I'=\{1,2\}$ for $w=s_2s_1$.}
		\label{fig:refinement-example}
	\end{figure}
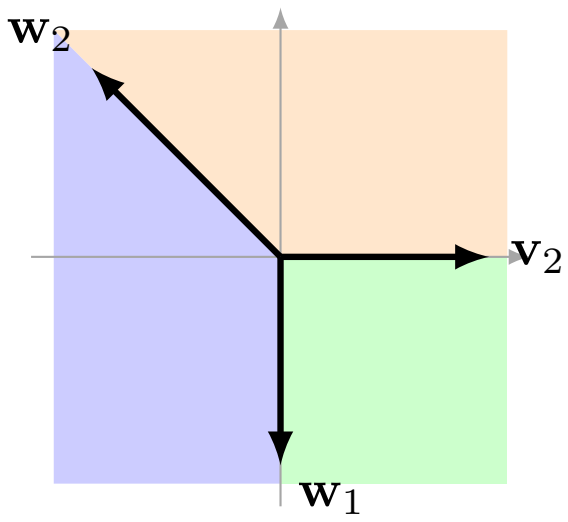
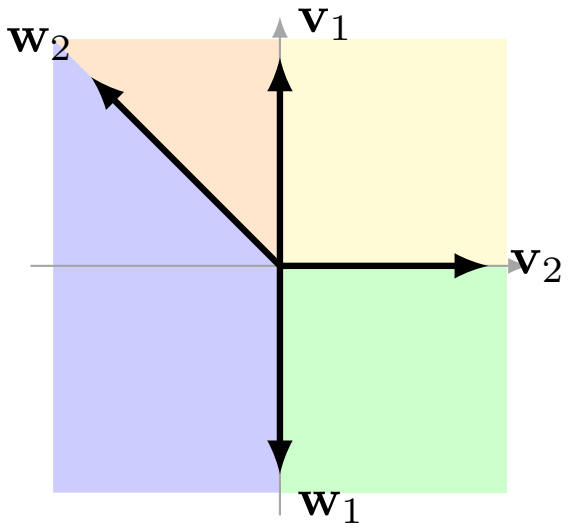
	
\end{example}

\begin{example}\label{example_partial_flag_cone1}
Let $w = s_1s_2 s_5s_4s_3 s_7s_6$ and $I = \{2,3,4,6,7\}$. The vectors $\mathbf v_a$ and $\mathbf w_a$ are the primitive ray generators considered in Example~\ref{example_cone_in_full_flag_1254376}. 
\begin{enumerate}
\item The fiber over $eP_I$ is indexed by $[e]=\{e,s_1,s_5,s_1s_5\}$. Theorem~\ref{fan in partial} gives 
\[
\begin{split}
C_e^I &= 
C_e^{[7]} \cup C_{s_1}^{[7]} \cup C_{s_5}^{[7]} \cup C_{s_1 s_5}^{[7]} \\
&= \Cone (\mathbf v_1, \mathbf v_2, \mathbf v_3, \mathbf v_4, \mathbf v_5, \mathbf v_6, \mathbf v_7) 
\cup \Cone (\mathbf w_1, \mathbf v_2, \mathbf v_3, \mathbf v_4, \mathbf v_5, \mathbf v_6, \mathbf v_7) \\
& \qquad \cup \Cone (\mathbf v_1, \mathbf v_2, \mathbf v_3, \mathbf v_4, \mathbf w_5, \mathbf v_6, \mathbf v_7) 
\cup \Cone (\mathbf w_1, \mathbf v_2, \mathbf v_3, \mathbf v_4, \mathbf w_5, \mathbf v_6, \mathbf v_7)  \\
&= \Cone (\mathbf v_1, \mathbf{w}_1, \mathbf v_2, \mathbf v_3, \mathbf v_4, \mathbf v_5, \mathbf{w}_5, \mathbf v_6, \mathbf v_7) \\
&= \Cone (\mathbf v_1, \mathbf{w}_1, \mathbf v_3, \mathbf v_4, \mathbf v_5, \mathbf{w}_5, \mathbf v_6, \mathbf v_7).
\end{split}
\]
The four cones are listed in Example~\ref{example_cone_in_full_flag_1254376}.
The last equality follows from $\mathbf v_2=\mathbf v_1+\mathbf w_1$.

\item For $u=s_5s_4s_6$, we have $[u]=\{s_5s_4s_6,s_1s_5s_4s_6\}$.
By Theorems~\ref{ray vector B} and~\ref{fan in partial},
\[
\begin{split}
C_{u}^I 
&= C_u^{[7]} \cup C_{s_1s_5s_4s_6}^{[7]} \\
&= \Cone ( \mathbf{v}_1, \mathbf{v}_2, \mathbf{v}_3, 
\mathbf{w}_4, \mathbf{w}_5, \mathbf{w}_6, \mathbf{v}_7) 
\cup \Cone ( \mathbf{w}_1, \mathbf{v}_2, \mathbf{v}_3, 
\mathbf{w}_4, \mathbf{w}_5, \mathbf{w}_6, \mathbf{v}_7)  \\
&= \Cone(\mathbf{v}_1, \mathbf{w}_1, \mathbf{v}_2, \mathbf{v}_3, 
\mathbf{w}_4, \mathbf{w}_5, \mathbf{w}_6, \mathbf{v}_7) \\
& = \Cone(\mathbf{v}_1, \mathbf{w}_1,  \mathbf{v}_3, 
\mathbf{w}_4, \mathbf{w}_5, \mathbf{w}_6, \mathbf{v}_7). 
\end{split}
\]
\end{enumerate}
\end{example}

%%%%%
\section{Directed graphs and equivalence classes}\label{sec_directed_path_graphps}
We use $\mathcal G_w$ to characterize the toric permutations
that are minimal representatives of their parabolic cosets.
For a Coxeter element $w$, we then describe the fibers of
$[e,w]\to W/W_{P_I}$ in terms of induced subgraphs of $\mathcal G_w$.

\subsection{The directed graph and minimal representatives}
\label{subsec:directed-graph}

\begin{definition}[{see \cite[Definition~14]{LMP_directed_Dynkin}}]
Let $w\in \mathfrak{S}_{n+1}$ be a toric permutation, and fix a reduced expression $w=s_{i_1}\cdots s_{i_m}$.
	The directed graph $\mathcal G_w$ has vertex set
	$\supp(w)=\{i_1,\ldots,i_m\}$ and edges
	\[
	(i_p,i_q)\in E(\mathcal G_w)
	\quad\Longleftrightarrow\quad
	q<p\ \text{ and }\ |i_p-i_q|=1.
	\]
	Its underlying graph is the subgraph of the type~$\dyn A_n$
	Dynkin diagram induced by $\supp(w)$.
\end{definition}

Any two reduced words of a toric permutation differ only by commutations of
nonadjacent simple reflections. Therefore the relative order of adjacent
indices is unchanged, and $\mathcal G_w$ is independent of the chosen
reduced word (see~\cite[Remark~16]{LMP_directed_Dynkin}).

\begin{example}\label{ex:running-directed-graph}
	Let $w=s_1s_2s_5s_4s_3s_7s_6\in\mathfrak S_8$.
	Comparing the positions of $s_a$ and $s_{a+1}$ in the word gives
	\[
	\mathcal G_w:\qquad 
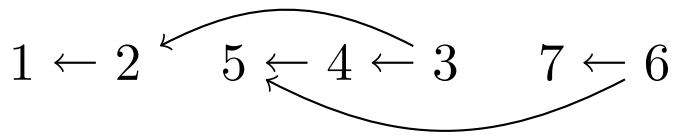
	\begin{tikzpicture}[baseline =-0.5ex, xscale=0.7]
		\foreach \x/\y in {1/1, 2/2, 3/5, 4/4, 5/3, 6/7, 7/6}{
			\node (\y) at (\x,0) {$\y$};
		}
		\draw[->] (2)--(1);
		\draw[->] (4)--(5);
		\draw[->] (3)--(4);
		\draw[->] (6)--(7);
		\draw[->] (3) to [bend right=20] (2);
		\draw[->] (6) to [bend left = 20] (5);
	\end{tikzpicture}
= 
	1\leftarrow 2\leftarrow 3
	\to 4\to 5
	\leftarrow 6\to 7.
	\]
%	Thus the arrows can be read directly from the reduced word: between two
%	adjacent indices, the arrow points from the letter occurring later to the
%	letter occurring earlier.  
\end{example}

\begin{remark}\label{rmk_compare_graphs}
	The directed graph $\mathcal G_w$ used here is the type~$\dyn{A}$
    specialization of the edge-labeled directed Dynkin diagram introduced by Lee--Masuda--Park in \cite[Definition~14]{LMP_directed_Dynkin}. 
	
	On the other hand, the graph $\Gamma(w)$ in \cite[Definition~6.11]{CNS26} records the
	same data in the present type~$\dyn{A}$ setting.
	More precisely, $\mathcal G_w$ is obtained from $\Gamma(w)$
	by relabeling each vertex $p$ by $i_p$ and
	reversing all arrows. For the reduced expression in
	Example~\ref{ex:running-directed-graph}, the directed graph $\Gamma(w)$ is
	\[
	1\to 2\to 5	\leftarrow 4\leftarrow 3 \to 7\leftarrow 6.
	\] 
\end{remark}

\begin{proposition}\label{relation of wi vi}
	Let $ w=s_{i_1}s_{i_2}\cdots s_{i_{n}}\in \mathfrak S_{n+1}$ be a Coxeter element. Then
	\[
	\mathbf w_a+\mathbf v_a = \sum_{(b,a)\in E(\mathcal G_w)} \mathbf v_b
	\]
	for every $a\in[n]$.
\end{proposition}
\begin{proof}
	By Theorem~\ref{ray vector B}, the coefficient of $\mathbf v_b$
	in $\mathbf w_a+\mathbf v_a$ is $1$ exactly when $b$ is adjacent
	to $a$ and $s_b$ occurs after $s_a$ in the reduced word.
	These are precisely the arrows $b\to a$ in $\mathcal G_w$.
\end{proof}

\begin{lemma}\label{lem:path-sum-identities}
	Let $w\in\mathfrak S_{n+1}$ be a Coxeter element, and let the vectors $\mathbf v_a,\mathbf w_a$ be those of
	Theorem~\ref{ray vector B}.
	If $c_0\to c_1\to\cdots\to c_r$ is a directed path and
	$c_{j-1}$ is the unique in-neighbor of $c_j$ in $\mathcal G_w$ for $1\leq j\leq r$, then
	\[
	\mathbf v_{c_0}=\mathbf v_{c_r}+\sum_{j=1}^r\mathbf w_{c_j}.
	\]
	The formula also holds for $r=0$, with an empty sum.
	Moreover, for $a\in[n]$, let
	\begin{equation}\label{eq_Pw}
	P_w(a) \colonequals \{b\in[n]\mid\text{there is a directed path from $b$ to $a$
		in $\mathcal G_w$}\},
	\end{equation}
	where a path of length zero is allowed. Then
	\[
	\mathbf v_a=-\sum_{b\in P_w(a)}\mathbf w_b.
	\]
\end{lemma}
\begin{proof}
	The path identity follows by summing the relations in Proposition~\ref{relation of wi vi}.  For the last
	identity, rewrite Proposition~\ref{relation of wi vi} as
	\[
	\mathbf v_a=-\mathbf w_a+
	\sum_{(b,a)\in E(\mathcal G_w)}\mathbf v_b.
	\] 
	We induct on the number of elements in $P_w(a)$. 
	If $a$ is a source, the sum is empty. 
	Otherwise, since the underlying graph is a path, the sets
	$P_w(b)$ for the in-neighbors $b$ of $a$ are pairwise disjoint
	and have union $P_w(a)\setminus\{a\}$. Substituting the induction
	hypothesis for each $\mathbf v_b$ gives the desired formula. 
\end{proof}

For a directed graph $\mathcal G$, put
\[
V_k^-(\mathcal G)=\{v\in V(\mathcal G)\mid\deg^-(v)=k\}.
\]
The vertices in $V_0^-(\mathcal G)$ are called \emph{sources}.

\begin{corollary}\label{cor_WPI_condition}
	Let $w\in\mathfrak S_{n+1}$ be a toric permutation and let
	$I\subseteq[n]$. Then $w\in W^{P_I}$ if and only if
	$V^-_0(\mathcal G_w)\subseteq I$.
\end{corollary}
\begin{proof}
	It is enough to prove that a vertex $i_j \in V(\mathcal G_w)$ is a source if and only if $s_{i_j} \in \Des_R(w)$. 
	A vertex $a$ is a source precisely when every letter to the right of
	$s_a$ commutes with $s_a$. In this case, $s_a$ can be moved to the end
	of the reduced word, so $s_a\in\Des_R(w)$. 
	Conversely, if $s_a\in\Des_R(w)$, some reduced word ends in $s_a$. Since all reduced words for $w$ differ only by commutations, $a$ is a source in $\mathcal G_w$. 
	Thus $\Des_R(w)=\{s_a\mid a\in V^-_0(\mathcal G_w)\}$,
	and the assertion follows.
\end{proof}
For $A\subseteq\supp(w)$, let $\mathcal G_w|_A$ denote the
subgraph of $\mathcal G_w$ induced by $A$. Passing to the subword
$w_A$ preserves the relative order of the letters indexed by $A$,
so $\mathcal G_{w_A}=\mathcal G_w|_A$. Applying
Corollary~\ref{cor_WPI_condition} to $w_A$ gives
\[
w_A\in W^{P_I}\quad\Longleftrightarrow\quad
V^-_0(\mathcal G_w|_A)\subseteq I.
\]
%More generally, for every $A\subset\supp(w)$, $w_A\in W^{P_I}$ if and only if $V^-_0(\mathcal G_w|_A)\subset I$.

\begin{example}[{Example~\ref{ex:running-directed-graph}, continued}]
	We have $V^-_0(\mathcal G_w)=\{3,6\}$. 
	Take $I=\{2,3,4,6,7\}$. Since both sources belong to $I$, Corollary~\ref{cor_WPI_condition} gives $w\in W^{P_I}$. 
\end{example}

%%%%%
\subsection{Subwords and parabolic fibers}\label{subsec:subwords-fibers}
Let $w\in \mathfrak{S}_{n+1}$ be a Coxeter element, and fix a reduced decomposition
\[
w=s_{i_1}s_{i_2}\cdots s_{i_{n}}.
\]
By the subword property of the Bruhat order, every element of
$[e,w]$ is represented by a subword of this expression.
Since the letters are distinct, different subwords have different
supports. Thus we have natural bijections
\[
2^{[n]}
\longleftrightarrow
\{v\in \mathfrak{S}_{n+1}\mid v\le w\}
\longleftrightarrow
\{\text{induced subgraphs of }\mathcal G_w\}.
\]
See also \cite[Proposition~5.1]{CNS26}.

For the permutation $w$ in Example~\ref{ex:running-directed-graph}, the Boolean
interval $[e,w]$ has $2^7=128$ elements.  Some examples of the corresponding
subwords and induced subgraphs are given in Table~\ref{table_primitive_rays_example}.

To determine the maximal cone of the fan of $X_w^I$ corresponding
to $w_AP_I$, we use $\mathcal G_w$ to describe the fiber
$[w_A]=[e,w]\cap w_AW_{P_I}$ of the projection $[e,w] \to W/W_{P_I}$.

\begin{lemma}\label{M_v [v]}
	Let $w\in\mathfrak S_{n+1}$ be a Coxeter element, let
	$I\subset[n]$ contain $V^-_0(\mathcal G_w)$, and let
	$w_A\leq w$ satisfy $w_A\in W^{P_I}$. Set
	\[
	M_A
	\colonequals
	\{a\in[n]\setminus A
	\mid a\notin I,\ 
	a\in V^-_0(\mathcal G_w|_{A\cup\{a\}})\}.
	\]
	Then the assignment $2^{M_A} \to [w_A]$ defined by $A' \mapsto w_{A\cup A'}$ is a bijection.
\end{lemma}
\begin{proof}
Since $[e,w]$ is a Boolean lattice, it suffices to prove that 	
	$u\in[w_A]$ if and only if $u=w_{A\cup A'}$ for some $A'\subset M_A$.
	If $u\in[w_A]$, its length-additive parabolic decomposition is
	$u=w_Az$ with $z\in W_{P_I}$. 
	Set $A'=\supp(z)$. Since $z\in W_{P_I}$, we have $A'\cap I=\varnothing$.
	Concatenating reduced words for $w_A$ and $z$ gives a reduced word
	for $u$. As $u\leq w$, the letters in this word are distinct.
	Thus $A'\cap A=\varnothing$ and $u=w_{A\cup A'}$.
	In this word, all letters indexed by $A$ precede those indexed by
	$A'$. Since reduced words for $u$ differ only by commutations,
	no arrow of $\mathcal G_w$ goes from $A$ to $A'$.
	Hence every $a\in A'$ is a source of $\mathcal G_w|_{A\cup\{a\}}$,
	so $A'\subseteq M_A$.

	Conversely, if $A'\subset M_A$, no arrow goes from $A$ to $A'$.
	Any letter of $A'$ lying before a letter of $A$ therefore commutes
	with it. Moving all such letters to the right gives
	$w_{A\cup A'}=w_Az$, with $z\in W_{P_I}$. Hence
	$w_{A\cup A'}\in[w_A]$. The uniqueness of subwords gives injectivity.
\end{proof}

\begin{example}[Example~\ref{ex:running-directed-graph}, continued]\label{ex:running-fiber}
    Continue with $I=\{2,3,4,6,7\}$. For $A=\varnothing$, the only vertices
outside $I$ are $1$ and $5$, and each is a source when added by itself.
Thus $M_\varnothing=\{1,5\}$ and $[e]=\{e,s_1,s_5,s_1s_5\}$.
Now take $A=\{2,3,6\}$, so $w_A=s_2s_3s_6$.
The arrows $2\to1$ and $6\to5$ exclude $1$ and $5$ from $M_A$.
Thus $M_A=\varnothing$ and $[w_A]=\{w_A\}$.
\end{example}
	
For any toric permutation $w$, the underlying graph of $\mathcal G_w$
is a disjoint union of paths, so every vertex has in-degree zero,
one, or two. Hence
\[
V(\mathcal G_w) = V^-_0(\mathcal G_w)
\sqcup V^-_1(\mathcal G_w) \sqcup V^-_2(\mathcal G_w).
\]

\begin{definition}
	Let $w$ be a toric permutation.
	For $a\in V^-_1(\mathcal G_w)$, define $\tau_w(a)$ to be its unique
	in-neighbor. This defines
	\[
	\tau_w\colon V^-_1(\mathcal G_w) \to V(\mathcal G_w),
	\qquad a \mapsto \tau_w(a). 
	\]
\end{definition}
When $w$ is fixed, we write $\tau = \tau_w$. 

\begin{example}[Example~\ref{ex:running-directed-graph}, continued]
	
Recall that
\[
\mathcal G_w:\qquad
1\leftarrow  2 \leftarrow 3
\to 4\to 5
\leftarrow 6\to 7.
\]
Thus $V^-_0(\mathcal G_w)=\{3,6\}, V^-_1(\mathcal G_w)=\{1,2,4,7\}, 
V^-_2(\mathcal G_w)=\{5\}$.
We obtain $\tau(1)=2, \tau(2)=3, \tau(4)=3, \tau(7)=6$.
\end{example}

%%%%%%%
\section{Fan structures of toric Schubert varieties}\label{sec_fan_structure}
In this section, we determine the primitive ray generators of the maximal cones in 
the fan of~$X_w^I$.
Unless explicitly stated otherwise, let $I\subset[n]$, and let
$w\in W^{P_I}$ be a Coxeter element. We denote the fan of $X_w^I$ by
$\Sigma_w^I$, and we simply write
\[
V^-_k\colonequals V^-_k(\mathcal G_w)
\qquad (k=0,1,2).
\]

\subsection{Primitive ray generators of maximal cones}

\begin{lemma} \label{lem:merged-cone-generators}
Let $w_A\leq w$ satisfy $w_A\in W^{P_I}$. Then
\[
C_{w_A}^I = 
\Cone\left( \{\mathbf w_a\mid a\in A\cup M_{A}\}
\cup 
\{\mathbf v_a\mid a\in[n]\setminus A\}
\right).
\]
\end{lemma}

\begin{proof}
Lemma~\ref{M_v [v]} identifies the fiber over $w_A W_P$ with the
subwords $w_{A\cup A'}$, where $A'\subset M_{A}$. The full flag cone
indexed by $A\cup A'$ is generated by $\mathbf w_a$ for
$a\in A\cup A'$ and by $\mathbf v_a$ for $a\notin A\cup A'$. Taking the
union over all $A'\subset M_{A}$ gives every $\mathbf w_a$ with
$a\in A\cup M_{A}$, while the choice $A'=\varnothing$ gives every
$\mathbf v_a$ with $a\notin A$. Theorem~\ref{fan in partial} now gives
the displayed generating set.
\end{proof}

\begin{example}
	Let $w=s_1s_2s_5s_4s_3s_7s_6\in\mathfrak S_8$ and $I=\{2,3,4,6,7\}$.
	\begin{enumerate}
		\item Let $A=\varnothing$, so that $w_A=e$. In this case,  $M_A=\{1,5\}$.
		By Lemma~\ref{lem:merged-cone-generators},
		\[
		\begin{aligned}
			C_e^I
			&=
			\Cone\bigl(
			\{\mathbf w_a\mid a\in A\cup M_A\}
			\cup
			\{\mathbf v_a\mid a\in[7]\setminus A\}
			\bigr)\\
			&=
			\Cone\bigl(
			\{\mathbf w_a\mid a\in\varnothing\cup\{1,5\}\}
			\cup
			\{\mathbf v_a\mid a\in[7]\}
			\bigr)\\
			&=
			\Cone(
			\mathbf w_1,\mathbf w_5,
			\mathbf v_1,\mathbf v_2,\mathbf v_3,\mathbf v_4,
			\mathbf v_5,\mathbf v_6,\mathbf v_7
			).
		\end{aligned}
		\]
		Since $\mathbf v_2=\mathbf w_1+\mathbf v_1$, the vector $\mathbf v_2$ is redundant (see Example~\ref{example_partial_flag_cone1}).
		
		\item Let $A=\{4,5,6\}$, so that $w_A=s_5s_4s_6$.
		In this case, $M_A=\{1\}$. By Lemma~\ref{lem:merged-cone-generators},
		\[
		\begin{aligned}
			C_{w_A}^I
			&=
			\Cone\bigl(
			\{\mathbf w_a\mid a\in A\cup M_A\}
			\cup
			\{\mathbf v_a\mid a\in[7]\setminus A\}
			\bigr)\\
			&=
			\Cone\bigl(
			\{\mathbf w_a\mid a\in\{1,4,5,6\}\}
			\cup
			\{\mathbf v_a\mid a\in\{1,2,3,7\}\}
			\bigr)\\
			&=
			\Cone(
			\mathbf w_1,\mathbf w_4,\mathbf w_5,\mathbf w_6,
			\mathbf v_1,\mathbf v_2,\mathbf v_3,\mathbf v_7
			).
		\end{aligned}
		\]
		Similarly, $\mathbf v_2$ is redundant (see Example~\ref{example_partial_flag_cone1}).
	\end{enumerate}
\end{example}

For a fan $\Sigma$ and for each ray $\rho \in \Sigma(1)$, 
let $u_\rho$ be the primitive generator of $\rho$.
We write
\[
\Prim(\Sigma) \colonequals \{u_\rho\mid \rho\in\Sigma(1)\}.
\]
Similarly, for a cone $\sigma\in\Sigma$, we write
\[
\Prim(\sigma) \colonequals \{u_\rho\mid \rho\in\sigma(1)\}.
\]

\begin{theorem}
\label{thm:direct-primary-rays}
Let $w_A\leq w$ satisfy $w_A\in W^{P_I}$, and set
$N_A=\tau(M_A\setminus V^-_2)$. Then $A\cap N_A=\varnothing$ and 
the primitive ray generators $\Prim(C_{w_A}^I)$ of the cone $C_{w_A}^I$ are given by 
\begin{equation}\label{eq:direct-primary-rays}
\Prim(C_{w_A}^I) =  
\{\mathbf w_a\mid a\in A\cup M_{A}\}
\cup 
\{\mathbf v_t\mid
t\in[n]\setminus(A\cup N_{A})\}.
\end{equation}
\end{theorem}
\begin{proof}
	Let $a\in M_A\setminus V^-_2$. Since $a\notin I$ and
	$V^-_0\subseteq I$, we have $a\in V^-_1$.
	By the definition of $M_A$, the unique in-neighbor $\tau(a)$
	of $a$ lies outside $A$. Hence $A\cap N_A=\varnothing$.
	
	Let $\mathcal R_A$ denote the right-hand side
	of~\eqref{eq:direct-primary-rays}. It is obtained from the
	generating set in Lemma~\ref{lem:merged-cone-generators}
	by removing the vectors $\mathbf v_t$ with $t\in N_A$.
	For each $a\in M_A\setminus V^-_2$,
	Proposition~\ref{relation of wi vi} gives
	\begin{equation}\label{eq:tau-local-relation}
		\mathbf v_{\tau(a)}=\mathbf v_a+\mathbf w_a.
	\end{equation}
	Fix $t\in N_A$ and set $c_0=t$. As long as $c_j\in N_A$,
	choose $c_{j+1}\in M_A\setminus V^-_2$ with
	$\tau(c_{j+1})=c_j$. This is possible by the definition of $N_A$.
	Since $\mathcal G_w$ is acyclic, the path ends at some
	$c_r\notin N_A$. Summing~\eqref{eq:tau-local-relation} along
	the path gives
	\[
	\mathbf v_t=\mathbf v_{c_r}+\sum_{j=1}^r\mathbf w_{c_j}.
	\]
	Here $r\geq1$ and $c_j\in M_A$ for $1\leq j\leq r$.
	In particular, $c_r\notin A\cup N_A$. Thus every vector on the
	right belongs to $\mathcal R_A$, and
	$C_{w_A}^I=\Cone(\mathcal R_A)$.
	
	We show that no vector in $\mathcal R_A$ is redundant. Set
	\[
	\mathcal B_A=
	\{\mathbf w_a\mid a\in A\}\cup
	\{\mathbf v_t\mid t\in[n]\setminus A\}.
	\]
	By Theorem~\ref{ray vector B}, the matrix with these columns
	in the order $i_1,\ldots,i_n$ is triangular with diagonal
	entries $\pm1$. Thus $\mathcal B_A$ is a lattice basis.
	For $c\in M_A$, neither $c$ nor any of its in-neighbors
	belongs to $A$. Consequently,
	\[
	\mathbf w_c=-\mathbf v_c+
	\sum_{(b,c)\in E(\mathcal G_w)}\mathbf v_b
	\]
	is the expansion of $\mathbf w_c$ in this basis.
	
	For $a\in A$, only $\mathbf w_a$ among the vectors in
	$\mathcal R_A$ has a nonzero $\mathbf w_a$-coordinate.
	For $a\in M_A$, only $\mathbf w_a$ has a negative
	$\mathbf v_a$-coordinate. In either case, $\mathbf w_a$
	cannot be a nonnegative linear combination of the other
	vectors in $\mathcal R_A$.
	
	Finally, let $t\in[n]\setminus(A\cup N_A)$ and suppose that
	$\mathbf v_t$ is a nonnegative linear combination of the other
	vectors in $\mathcal R_A$. Comparing the $\mathbf w_a$-coordinates
	for $a\in A$ shows that all coefficients of these $\mathbf w_a$
	vanish. Hence
	\[
	\mathbf v_t=
	\sum_{\substack{s\in[n]\setminus(A\cup N_A)\\s\ne t}}
	\alpha_s\mathbf v_s
	+\sum_{c\in M_A}\gamma_c\mathbf w_c,
	\qquad \alpha_s,\gamma_c\geq0.
	\]
	The set $S=\{c\in M_A\mid\gamma_c>0\}$ is nonempty by
	linear independence of $\mathcal B_A$.
	Choose a source $c$ of $\mathcal G_w|_S$.
	Since $c\notin I$ and $V^-_0\subseteq I$, the vertex $c$ has
	at least one in-neighbor in $\mathcal G_w$.
	
	Let $p$ be any such in-neighbor. Then $p\notin A$ because
	$c\in M_A$, and $p\notin S$ because $c$ is a source of
	$\mathcal G_w|_S$. Thus $\gamma_c\mathbf w_c$ contributes
	$\gamma_c>0$ to the $\mathbf v_p$-coordinate on the right,
	and no term contributes a negative amount. Comparing the two
	sides gives $p=t$. Since this holds for every in-neighbor of
	$c$, we have $c\in M_A\setminus V^-_2$ and $\tau(c)=t$.
	This contradicts $t\notin N_A$.
	
	It follows that the vectors in $\mathcal R_A$ generate
	precisely the extremal rays of $C_{w_A}^I$. They are primitive
	by Theorem~\ref{ray vector B}, since the two fans are defined
	in the same cocharacter lattice. Therefore, 
	$\mathcal R_A=\Prim(C_{w_A}^I)$.
\end{proof}

\begin{example}[Example~\ref{ex:running-directed-graph}, continued]

	Let $I=\{2,3,4,6,7\}$. Recall that
	\[
	\mathcal G_w:\qquad
	1\leftarrow 2\leftarrow 3
	\to 4\to 5
	\leftarrow 6\to 7.
	\]
	
For some subsets $A\subset [7]$, the sets
$M_A$, $N_A$, and the corresponding primitive ray generators are given in the
following table.

\begin{center}
	\renewcommand{\arraystretch}{1.3}
	\setlength{\tabcolsep}{3.5pt}
	\begin{table}[h]
		\centering
		\begin{tabular}{c|c|c|c|c|c}
			\toprule
			$A$ & $w_A$ & $\mathcal G_w|_A$ & $M_A$ & $N_A$ & $\Prim(C_{w_A}^I)$ \\
			\midrule
			
			$[7]$
			& $w$
			& $1\leftarrow2\leftarrow3\rightarrow4\rightarrow5\leftarrow6\rightarrow7$
			& $\varnothing$
			& $\varnothing$
			& $\{\mathbf w_1,\mathbf w_2,\mathbf w_3,\mathbf w_4,\mathbf w_5,\mathbf w_6,\mathbf w_7\}$
			\\
			
			$\{2,3,6\}$
			& $s_2s_3s_6$
			& $\mathcolor{gray}{1\leftarrow}
			\mathcolor{red}{2\leftarrow3}
			\mathcolor{gray}{\rightarrow4\rightarrow5\leftarrow}
			\mathcolor{red}{6}
			\mathcolor{gray}{\rightarrow7}$
			& $\varnothing$
			& $\varnothing$
			& $\{\mathbf w_2,\mathbf w_3,\mathbf w_6\}
			\cup
			\{\mathbf v_1,\mathbf v_4,\mathbf v_5,\mathbf v_7\}$
			\\
			
			$\{2,3,7\}$
			& $s_2s_3s_7$
			& $\mathcolor{gray}{1\leftarrow}
			\mathcolor{red}{2\leftarrow3}
			\mathcolor{gray}{\rightarrow4\rightarrow5\leftarrow6\rightarrow}
			\mathcolor{red}{7}$
			& $\{5\}$
			& $\varnothing$
			& $\{\mathbf w_2,\mathbf w_3,\mathbf w_5,\mathbf w_7\}
			\cup
			\{\mathbf v_1,\mathbf v_4,\mathbf v_5,\mathbf v_6\}$
			\\
			
			$\{4,5,6\}$
			& $s_5s_4s_6$
			& $\mathcolor{gray}{1\leftarrow2\leftarrow3\rightarrow}
			\mathcolor{red}{4\rightarrow5\leftarrow6}
			\mathcolor{gray}{\rightarrow7}$
			& $\{1\}$
			& $\{2\}$
			& $\{\mathbf w_1,\mathbf w_4,\mathbf w_5,\mathbf w_6\}
			\cup
			\{\mathbf v_1,\mathbf v_3,\mathbf v_7\}$
			\\
			
			$\varnothing$
			& $e$
			& $\mathcolor{gray}{
				1\leftarrow2\leftarrow3\rightarrow4\rightarrow5\leftarrow6\rightarrow7}$
			& $\{1,5\}$
			& $\{2\}$
			& $\{\mathbf w_1,\mathbf w_5\}
			\cup
			\{\mathbf v_1,\mathbf v_3,\mathbf v_4,\mathbf v_5,\mathbf v_6,\mathbf v_7\}$
			\\
			
			\bottomrule
		\end{tabular}
		\caption{The sets $M_A$, $N_A$, and the primitive ray generators for selected subsets $A \subseteq [7]$.}
		\label{table_primitive_rays_example}
	\end{table}
\end{center}

For instance, let $A=\{2,3,7\}$. Then $5\in M_A$, since $5\notin I$
and $5$ is a source of $\mathcal G_w|_{A\cup\{5\}}$. Since
$5\in V^-_2$, we have $N_A=\tau(M_A\setminus V^-_2)=\varnothing$.
Hence $\Prim(C_{w_A}^I)
= \{\mathbf w_2,\mathbf w_3,\mathbf w_5,\mathbf w_7\}
\cup \{\mathbf v_1,\mathbf v_4,\mathbf v_5,\mathbf v_6\}$.

On the other hand, let $A=\{4,5,6\}$. In this case,
$M_A=\{1\}$. Since $1\notin V^-_2$ and
$\tau(1)=2$, we obtain $N_A=\{2\}$.
Therefore $\Prim(C_{w_A}^I) =
\{\mathbf w_1,\mathbf w_4,\mathbf w_5,\mathbf w_6\}
\cup \{\mathbf v_1,\mathbf v_3,\mathbf v_7\}$.
\end{example}

\begin{proposition}\label{count primary generators}
For every $w_A\leq w$ with $w_A\in W^{P_I}$, we get 
\[
\left|\Prim(C_{w_A}^I)\right|
= n+|M_A|- \left|\tau(M_A\setminus  V^-_2)\right|.
\]
\end{proposition}

\begin{proof}
The sets $A$ and $M_A$ are disjoint, and
Theorem~\ref{thm:direct-primary-rays} gives $A\cap\tau(M_A\setminus  V^-_2)=\varnothing$.
The two families in \eqref{eq:direct-primary-rays} are also disjoint.
Counting them therefore gives
\[
\begin{aligned}
\left|\Prim(C_{w_A}^I)\right|
&=
|A|+|M_A|
+n-\left|A\cup\tau(M_A\setminus  V^-_2)\right|\\
&=
n+|M_A|-
\left|\tau(M_A\setminus  V^-_2)\right|.
\end{aligned}
\]
Hence the result follows. 
\end{proof}

\begin{remark}\label{rmk:simplicial-smooth}
	For a toric Schubert variety $X_w^I$ of type~$\dyn A$, the following statements are equivalent: 
	\begin{enumerate}
		\item $\Sigma_w^I$ is simplicial. 
		\item $X_w^I$ is rationally smooth. 
		\item $X_w^I$ is smooth. 
	\end{enumerate}
The equivalence of \textup{(1)} and \textup{(2)} follows from
\cite[Theorem~11.4.8]{CLS11}. The equivalence of \textup{(2)}
and \textup{(3)} is Peterson's theorem \cite{CK03}
(see also \cite[Corollary~3.11]{RS16} for partial flag varieties).
\end{remark}

\begin{corollary}[{cf.~\cite[Corollary~6.12]{CNS26}}]
\label{smoothness criterion explicit}
Let $w\in\mathfrak S_{n+1}$ be a toric permutation, 
and let $I \subseteq [n]$ contain all sources of $\mathcal G_w$. 
Then $X_w^I$ is smooth if and only if the following conditions hold:
\begin{enumerate}
	\item $V^-_2\subset I$;
	\item for every source $a\in V^-_0$ such that
	$\{a-1,a+1\}\subset \supp(w)$, at least one of $a-1$ and $a+1$
	belongs to $I$.
\end{enumerate}
\end{corollary}
\begin{proof}
	By Corollary~\ref{cor_WPI_condition}, we have $w\in W^{P_I}$.
By Proposition~\ref{prop_product}, smoothness and conditions
\textup{(1)} and \textup{(2)} can be checked on each connected
component of the support. If $w=e$, then $X_w^I$ is a point
and both conditions are vacuous. A singleton component gives
a factor isomorphic to $\mathbb P^1$ and satisfies both conditions.
Thus, after relabeling, we may assume that $w$ is a Coxeter element. 
	
Put $K=[n]\setminus I$.
Since $M_\varnothing=K$, Proposition~\ref{count primary generators}
gives
\[
\bigl|\Prim(C_{e}^I)\bigr|
=n+|K|-\bigl|\tau(K\setminus V^-_2)\bigr|.
\]
If $X_w^I$ is smooth, the left-hand side equals $n$, so
\[
|K|
=\bigl|\tau(K\setminus V^-_2)\bigr|
\leq |K\setminus V^-_2|
\leq |K|.
\]
Hence $K\cap V^-_2=\varnothing$ and $\tau|_K$ is injective.
Conversely, suppose that $K\cap V^-_2=\varnothing$ and
$\tau|_K$ is injective.
Since $M_A\subset K$, Proposition~\ref{count primary generators}
gives $|\Prim(C_{w_A}^I)|=n$ for every maximal cone.
Thus the fan is simplicial, and $X_w^I$ is smooth by
Remark~\ref{rmk:simplicial-smooth}.

The first property $K\cap V^-_2=\varnothing$ is precisely~\textup{(1)}.
Under~\textup{(1)}, every vertex of $K$ has in-degree one,
because $V^-_0\subset I$.
Injectivity of $\tau|_K$ fails exactly when two vertices of $K$
have a common in-neighbor $a$.
In a path graph, these vertices must be $a-1$ and $a+1$,
and $a$ must be a source.
Conversely, if~\textup{(2)} fails at a source $a$, then
$\tau(a-1)=a=\tau(a+1)$.
Thus injectivity is equivalent to~\textup{(2)}, completing the proof. 
\end{proof}

\begin{remark}
	\label{rmk:comparison-CNS}
	Corollary~\ref{smoothness criterion explicit} agrees with the
	type~$\dyn A$ specialization of
	\cite[Corollary~6.12]{CNS26}.
	Under the graph comparison in Remark~\ref{rmk_compare_graphs},
	their marked positions correspond to $\supp(w)\setminus I$,
	and their arrows are reversed.
	Their condition that every marked vertex has exactly one
	outgoing edge, with pairwise distinct targets, therefore becomes
	\[
	\supp(w)\setminus I\subset V^-_1
	\qquad\text{and}\qquad
	\tau|_{\supp(w)\setminus I}\text{ is injective}.
	\]
\end{remark} 
\begin{example}[Example~\ref{ex:running-directed-graph}, continued]
	We have $V^-_0=\{3,6\}$ and $V^-_2=\{5\}$.
	The table below lists $\Prim(C_e^I)$ for three choices of $I$.
	
	\begin{center}
		\renewcommand{\arraystretch}{1.5}
		\begin{tabular}{c|c|c|c}
			\toprule
			$I$
			& Condition {\rm(1)}
			& Condition {\rm(2)}
			& $\Prim(C_{e}^I)$ \\
			\midrule
			
			$\{2,3,4,6,7\}$
			& No
			& Yes
			&
			$\{\mathbf w_1,\mathbf w_5\}
			\cup
			\{\mathbf v_1,\mathbf v_3,\mathbf v_4,
			\mathbf v_5,\mathbf v_6,\mathbf v_7\}$
			\\
			
			$\{3,5,6\}$
			& Yes
			& No
			&
			$\{\mathbf w_1,\mathbf w_2,\mathbf w_4,\mathbf w_7\}
			\cup
			\{\mathbf v_1,\mathbf v_4,\mathbf v_5,\mathbf v_7\}$
			\\
			
			$\{2,3,5,6\}$
			& Yes
			& Yes
			&
			$\{\mathbf w_1,\mathbf w_4,\mathbf w_7\}
			\cup
			\{\mathbf v_1,\mathbf v_4,\mathbf v_5,\mathbf v_7\}$
			\\
			
			\bottomrule
		\end{tabular}
	\end{center}
	
In the first case, condition {\rm(1)} fails, and in the second case,
condition {\rm(2)} fails. In both cases,
$\Prim(C_{e}^I)$ has eight elements, so the maximal cone
corresponding to $e$ is not simplicial. Hence $X_w^I$ is not smooth.
In the last case, both conditions hold, so
Corollary~\ref{smoothness criterion explicit} shows that $X_w^I$ is
smooth.
\end{example}

\subsection{Changing the parabolic subgroup}
%Every ray of $\Sigma_w^I$ is a ray of $C_e^I$ or $C_w^I$.
Put
\begin{equation}\label{eq_UI_and_OI}
	U_I\colonequals[n]\setminus(I\cup V^-_2),
	\qquad
	\Omega_I\colonequals[n]\setminus\tau(U_I).
\end{equation}

\begin{proposition} 
\label{union of primary generators}
Let $I\subset[n]$ contain $ V^-_0$. Then
\[
\Prim(\Sigma_w^I) 
=
\Prim(C_{w}^I)\cup
\Prim(C_{e}^I)
=
\{\mathbf w_a\mid a\in[n]\}
\cup
\{\mathbf v_t\mid t\in\Omega_I\}.
\]
\end{proposition}

\begin{proof}
	Theorem~\ref{thm:direct-primary-rays} gives $\Prim(C_{w}^I)=\{\mathbf w_a\mid a\in[n]\}$ and $\Prim(C_{e}^I)=
	\{\mathbf w_a\mid a\notin I\}\cup\{\mathbf v_t\mid t\in\Omega_I\}$.	Thus the displayed union is contained in $\Prim(\Sigma_w^I)$.
	For the reverse inclusion, it suffices to consider the vectors $\mathbf v_t$. 
	Suppose $\mathbf v_t\in\Prim(C_{w_A}^I)$, so
	$t\notin A\cup N_A$. If $t=\tau(h)$ for some $h\in U_I$, then
	$h\in A$ would be a source of $\mathcal G_w|_A$ outside $I$,
	contrary to Corollary~\ref{cor_WPI_condition}. Hence $h\notin A$.
	Since its only in-neighbor $t$ also lies outside $A$, we obtain
	$h\in M_A\setminus V^-_2$ and $t\in N_A$, again a contradiction.
	Therefore $t\in\Omega_I$, proving the result.
\end{proof}

Let $\Sigma$ be a simplicial fan and let $\rho$ be a new ray in its support.
The \emph{star subdivision at $\rho$} replaces each cone $\sigma\in\Sigma$
containing $\rho$ by the cones $\Cone(\rho,\gamma)$, where $\gamma$ ranges
over the faces of $\sigma$ that do not contain $\rho$, together with the
faces of these new cones. For a cone $\tau\in\Sigma$ of dimension at least
two, the \emph{star subdivision at $\tau$} uses the ray through the sum
of the primitive ray generators of $\tau$.
If $\Sigma$ is smooth, the star subdivision at $\tau$ corresponds to
the blowup of $X_\Sigma$ along the torus-invariant orbit closure
$V(\tau)$ (see \cite[\S3.3]{CLS11}).

\begin{theorem}\label{thm:parabolic-enlargement}
Let $w\in W^{P_I}$ be a Coxeter element, let $h\in[n]\setminus I$, and put $I'=I\cup\{h\}$. Then
$w\in W^{P_{I'}}$, and the fan of $X_w^{I'}$ refines the fan of
$X_w^I$ in the following way. 

\begin{enumerate}
\item 
If $h\in  V^-_2$, then $\Prim(\Sigma_w^{I'})=\Prim(\Sigma_w^I)$.

\item 
If $h\notin  V^-_2$, then $\tau(h)$ is defined and
\[
\Prim(\Sigma_w^{I'}) = 
\begin{cases}
\Prim(\Sigma_w^I)\cup\{\mathbf v_{\tau(h)}\},
&
\tau^{-1}(\tau(h))\cap U_I=\{h\},\\
\Prim(\Sigma_w^I),
&
\tau^{-1}(\tau(h))\cap U_I\ne\{h\}.
\end{cases}
\]
\end{enumerate}
Whenever the refinement introduces the ray generated by
$\mathbf v_{\tau(h)}$, there is a directed path
$c_0\to\cdots\to c_r$ with $r\geq0$, $c_0=h$,
$c_0,\ldots,c_r\in U_I$, and $c_r\in\Omega_I$. Moreover,
\begin{equation}\label{eq_sum_v_tau_h}
	\mathbf v_{\tau(h)}=\mathbf v_{c_r}+\sum_{j=0}^r\mathbf w_{c_j}.
\end{equation}
If, in addition, $\Sigma_w^I$ is simplicial, then $\sigma_h \colonequals \Cone(\mathbf w_{c_0},\ldots,\mathbf w_{c_r},\mathbf v_{c_r})$
is a cone of $\Sigma_w^I$, and $\Sigma_w^{I'}$ is the star subdivision
of $\Sigma_w^I$ at $\sigma_h$.
\end{theorem}

\begin{proof}
Recall the definitions of $U_I$ and $\Omega_I$ in~\eqref{eq_UI_and_OI}. 
Suppose first that $h\in V^-_2$. Since $h\notin I$, we have $I'\cup V^-_2=I\cup V^-_2$, and hence $U_{I'}=U_I$.
Therefore $\Omega_{I'}=\Omega_I$.
By Proposition~\ref{union of primary generators}, we get $\Prim(\Sigma_w^{I'})=\Prim(\Sigma_w^I)$.

Now suppose that $h\notin V^-_2$. Since $h\notin I$ and
$V^-_0\subset I$, the vertex $h$ has in-degree one.
Thus $\tau(h)$ is defined. Moreover, $h\in U_I$ and $U_{I'}=U_I\setminus\{h\}$.
If $\tau^{-1}(\tau(h))\cap U_I=\{h\}$,
then removing $h$ from $U_I$ removes $\tau(h)$ from the image of
$\tau$. Hence $\tau(U_{I'}) = \tau(U_I)\setminus\{\tau(h)\}$, and therefore $\Omega_{I'} = \Omega_I\cup\{\tau(h)\}$.
By Proposition~\ref{union of primary generators}, we get $\Prim(\Sigma_w^{I'})
= \Prim(\Sigma_w^I)\cup\{\mathbf v_{\tau(h)}\}$.
Otherwise, some $h'\in U_I\setminus\{h\}$ satisfies
$\tau(h')=\tau(h)$. Hence $\tau(U_{I'})=\tau(U_I)$, so
$\Omega_{I'}=\Omega_I$ and
$\Prim(\Sigma_w^{I'})=\Prim(\Sigma_w^I)$.

Now assume that the refinement introduces the ray generated by
$\mathbf v_{\tau(h)}$.
Starting at $c_0=h$, follow edges $c_j\to c_{j+1}$ with
$c_{j+1}\in U_I$ until reaching a vertex $c_r\notin\tau(U_I)$.
Such an edge exists whenever the current vertex is not in $\Omega_I$,
and the process terminates because $\mathcal G_w$ is acyclic.
Lemma~\ref{lem:path-sum-identities}, applied to
$\tau(h)\to h\to\cdots\to c_r$, gives~\eqref{eq_sum_v_tau_h}.

Assume now that $\Sigma_w^I$ is simplicial.
By Remark~\ref{rmk:simplicial-smooth} and the proof of
Corollary~\ref{smoothness criterion explicit}, we have
$U_I=[n]\setminus I$ and $\tau$ is injective on $U_I$.
Thus the new ray occurs for every $h\notin I$.
Since $c_0,\ldots,c_r\in U_I$ and $c_r\in\Omega_I$,
Theorem~\ref{thm:direct-primary-rays} gives
\[
\{\mathbf w_{c_0},\ldots,\mathbf w_{c_r},\mathbf v_{c_r}\}
\subseteq\Prim(C_e^I).
\]
Every subset of the rays of a simplicial cone spans
a face, so $\sigma_h$ is a cone of $\Sigma_w^I$. The relation~\eqref{eq_sum_v_tau_h}
has strictly positive coefficients on all the rays of $\sigma_h$, and 
hence $\mathbf v_{\tau(h)}\in\operatorname{relint}(\sigma_h)$.

Put $\rho_h=\Cone(\mathbf v_{\tau(h)})$.
By Proposition~\ref{parabolic projection gives refinement},
$\Sigma_w^{I'}$ refines $\Sigma_w^I$ with the same support.
By the preceding description of the ray sets, $\rho_h$ is the only new ray. 
Let $\sigma$ be a maximal cone of $\Sigma_w^I$.
The only rays of the refinement contained in $\sigma$ are
the rays of $\sigma$ and, if $\rho_h\subseteq\sigma$, the ray
$\rho_h$. Since $\sigma$ is simplicial, it is unchanged if it
does not contain $\rho_h$.

Suppose that $\rho_h\subseteq\sigma$. Every maximal cone of
the refinement contained in $\sigma$ must have $\rho_h$ as a ray.
Otherwise it would equal $\sigma$, which cannot be a cone of
the refinement since $\rho_h$ is not a face of $\sigma$.
The remaining rays must therefore be exactly $n-1$ of the
original rays of $\sigma$. They span a facet $\gamma$ of
$\sigma$ not containing $\rho_h$.
Conversely, each such facet is unchanged, since it is simplicial
and contains no new ray. As the refined cones cover $\sigma$,
this facet is a face of a maximal cone of the refinement in
$\sigma$. That cone must be $\Cone(\rho_h,\gamma)$.

Thus the refinement is the star subdivision at $\rho_h$.
By~\eqref{eq_sum_v_tau_h}, $\mathbf v_{\tau(h)}$ is the sum of
the primitive ray generators of $\sigma_h$, so this is the star
subdivision at $\sigma_h$.
\end{proof}

\begin{proof}[Proof of Theorem~\ref{thm:intro-enlargement}]
	The first assertion follows from
	Proposition~\ref{parabolic projection gives refinement}.
	Let $L$ be the Levi subgroup used in the proof of
	Proposition~\ref{prop_product}. The projection restricts to
	\[
	L/(L\cap P_{I'})\longrightarrow L/(L\cap P_I),
	\qquad g(L\cap P_{I'})\longmapsto g(L\cap P_I).
	\]
	Under the block decompositions in that proof, the projection
	therefore acts as the identity on each factor whose support
	does not contain $h$. In particular, if $h\notin\supp(w)$,
	the projection is an isomorphism on the Schubert varieties.
	
	Now suppose that $h\in\supp(w)$ and that $X_w^I$ is smooth.
	Each factor is smooth. The component containing $h$ cannot be
	a singleton, since then $h$ would be a source and hence lie in $I$.
	Apply Theorem~\ref{thm:parabolic-enlargement} to this component.
	By Corollary~\ref{smoothness criterion explicit} and its proof,
	the new ray occurs. The resulting star subdivision on this
	factor induces the star subdivision of the product fan at the
	product of the corresponding face with the zero cones of the
	other factors. This is a face of $C_e^I$. Since the fan is
	smooth, the induced morphism is the blowup along the smooth
	orbit closure associated with this face, which contains $eP_I$
	(see \cite[\S3.3]{CLS11}).
\end{proof}

\begin{remark}
Corollary~\ref{smoothness criterion explicit} shows how smoothness
changes as the subset $I$ is enlarged. Let $I'=I\cup\{h\}$.
If $h\in V^-_2$, then
\[
V^-_2\setminus I'
=
\bigl(V^-_2\setminus I\bigr)\setminus\{h\},
\]
so one vertex preventing the first condition of
Corollary~\ref{smoothness criterion explicit} is removed.

Similarly, if a source $a\in V^-_0$ satisfies
$\{a-1,a+1\}\subseteq \supp(w)\setminus I$, then adding either
neighbor to $I$ makes condition~\textup{(2)} hold at $a$.
Both conditions in Corollary~\ref{smoothness criterion explicit} are preserved when $I$ is enlarged. 
In particular, once $X_w^I$ is smooth, $X_w^J$ is also smooth for every
$J$ with $I\subset J\subset[n]$.
\end{remark}
\begin{example}
	Recall that $w=s_1s_2s_5s_4s_3s_7s_6\in\mathfrak S_8$ and
	\[
	\mathcal G_w:
	\qquad
	1\leftarrow2\leftarrow3\rightarrow4\rightarrow5
	\leftarrow6\rightarrow7.
	\]
	Take $I=\{3,4,5,6\}$. Then $X_w^I$ is smooth by Corollary~\ref{smoothness criterion explicit}.
	Let $h=2$ and put $I'=I\cup\{2\}=\{2,3,4,5,6\}$.
	We have $U_I = [7]\setminus(I\cup V^-_2) = \{1,2,7\}$,
	and since $\tau(1)=2,\tau(2)=3,\tau(7)=6$,
	we obtain $\Omega_I=[7]\setminus\tau(U_I)=\{1,4,5,7\}$.
	Moreover, $\tau(h)=3$ and $\tau^{-1}(3)\cap U_I = \{2,4\}\cap\{1,2,7\}=\{2\}=\{h\}$.
	Thus, by Theorem~\ref{thm:parabolic-enlargement},
	the refinement from $\Sigma_w^I$ to $\Sigma_w^{I'}$
	introduces the new ray generated by $\mathbf v_3$.
	Starting from $c_0=h=2$, the directed path in
	Theorem~\ref{thm:parabolic-enlargement} is $2 \to 1$,  where $1\in\Omega_I$. Hence $\mathbf v_3 = \mathbf w_2+\mathbf w_1+\mathbf v_1$, and therefore
	$\sigma_h=\Cone(\mathbf w_2,\mathbf w_1,\mathbf v_1)$.
	Since $X_w^I$ is smooth, $\Sigma_w^I$ is simplicial.
	Thus, by Theorem~\ref{thm:parabolic-enlargement},
	$\Sigma_w^{I'}$ is the star subdivision of
	$\Sigma_w^I$ at $\sigma_h$.
\end{example}

\begin{example}
Let $w=s_1s_3s_2\in \mathfrak{S}_4$. Then
\[
\mathcal G_w:\qquad
1\leftarrow2\rightarrow3,
\]
so $V^-_0=\{2\}, V^-_2=\varnothing$.
For $I=\{2\}$, neither neighbor of the source $2$ belongs to $I$.
Hence the second condition in
Corollary~\ref{smoothness criterion explicit} fails, and
$X_w^{\{2\}}$ is singular.

If we enlarge $I$ by adding either $1$ or $3$, then the second
condition is satisfied. Thus both $X_w^{\{1,2\}}$ and $X_w^{\{2,3\}}$
are smooth. Enlarging $I$ further to $\{1,2,3\}$ preserves
smoothness. The corresponding polytopes are shown in
Figure~\ref{fig:smoothness-refinement-example}.
	\begin{figure}[H]
		\centering

			\begin{tikzpicture}
				
				% 123
				%			\node at (3, -1.2) {\textbf{123}};
				
				\node (2) at (-5.5, 1.5) {
			\begin{tikzpicture}[
				x={(0.9cm,-0.20cm)},
				y={(0.55cm,0.30cm)},
				z={(0cm,0.90cm)},
				scale=0.65,
				edge/.style={thick, draw=blue!70},
				back/.style={thick, draw=blue!50, dashed},
				facet/.style={fill=blue!15, opacity=0.25}
				]
				
				% Bottom vertices: z=-1
				\coordinate (A) at (-2,-2,-1);
				\coordinate (B) at (-2, 1,-1);
				\coordinate (C) at ( 1, 1,-1);
				\coordinate (D) at ( 1,-2,-1);
				
				% Top vertices: z=1
				\coordinate (E) at (0,0,1);
				\coordinate (F) at (0,1,1);
				\coordinate (G) at (1,1,1);
				\coordinate (H) at (1,0,1);
				
				% Facets
				% z=-1
				\fill[facet] (A)--(B)--(C)--(D)--cycle;
				
				% z=1
				\fill[facet] (E)--(F)--(G)--(H)--cycle;
				
				% x=1
				\fill[facet] (D)--(C)--(G)--(H)--cycle;
				
				% y=1
				\fill[facet] (B)--(C)--(G)--(F)--cycle;
				
				% z-x=1
				\fill[facet] (A)--(B)--(F)--(E)--cycle;
				
				% z-y=1
				\fill[facet] (A)--(D)--(H)--(E)--cycle;
				
				% Hidden edges
				\draw[back] (A)--(B);
				\draw[back] (B)--(C);
				\draw[back] (B)--(F);
				
				% Visible bottom edges
				\draw[edge] (A)--(D);
				\draw[edge] (D)--(C);
				
				% Visible top edges
				\draw[edge] (E)--(F);
				\draw[edge] (F)--(G);
				\draw[edge] (G)--(H);
				\draw[edge] (H)--(E);
				
				% Side edges
				\draw[edge] (A)--(E);
				\draw[edge] (C)--(G);
				\draw[edge] (D)--(H);

			\end{tikzpicture}
				};
				
				% 12
				%			\node at (-1, 1.3) {\textbf{23}};
				\node (12) at (-1, 3) {
					\begin{tikzpicture}[
						x={(0.9cm,-0.20cm)},
						y={(0.55cm,0.30cm)},
						z={(0cm,0.90cm)},
						scale=0.55,
						edge/.style={thick, draw=blue!70},
						back/.style={thick, draw=blue!50, dashed},
						facet/.style={fill=blue!15, opacity=0.25}
						]
						
						% Bottom vertices: z=-1
						\coordinate (A) at (-2,-2,-1);
						\coordinate (B) at (-2, 2,-1);
						\coordinate (C) at ( 1, 2,-1);
						\coordinate (D) at ( 1,-2,-1);
						
						% Top vertices: z=1
					
						\coordinate (G) at (1,1,2);
						\coordinate (H) at (1,2,2);
						
						% Facets
						% z=-1
						\fill[facet] (A)--(B)--(C)--(D)--cycle;
						\fill[facet] (A)--(B)--(H)--(G)--cycle;
						\fill[facet] (A)--(D)--(G)--cycle;
						\fill[facet] (D)--(C)--(H)--(G)--cycle;
						\fill[facet] (C)--(H)--(B)--cycle;

						% Hidden edges

						% Visible bottom edges

						% Visible top edges

						% Side edges
						\draw[back] (A)--(B);	\draw[edge] (A)--(D);	\draw[edge] (C)--(D);
						\draw[edge] (A)--(G);	\draw[edge] (D)--(G);	\draw[edge] (C)--(H);
						\draw[edge] (H)--(G);	\draw[back] (B)--(H);	\draw[back] (C)--(B);

					\end{tikzpicture}
				};
				
				% 23
				%			\node at (-1.2, -3.5) {\textbf{13}};
				\node (23) at (-1.2, 0) {
					\begin{tikzpicture}[
						x={(0.9cm,-0.20cm)},
						y={(0.55cm,0.30cm)},
						z={(0cm,0.90cm)},
						scale=0.55,
						edge/.style={thick, draw=blue!70},
						back/.style={thick, draw=blue!50, dashed},
						facet/.style={fill=blue!15, opacity=0.25}
						]
						
						% Bottom vertices: z=-1
						\coordinate (A) at (-2,-2,-1);
						\coordinate (B) at (-2, 1,-1);
						\coordinate (C) at ( 1, 1,-1);
						\coordinate (D) at ( 1,-2,-1);
						\coordinate (F) at (2,1,-1);
						\coordinate (I) at (2,-2,-1);
						% Top vertices: z=1
						
						\coordinate (G) at (1,1,2);
						\coordinate (H) at (2,1,2);
						
						% Facets
						% z=-1
						\fill[facet] (A)--(B)--(G)--cycle;
						\fill[facet] (A)--(B)--(F)--(I)--cycle;
						\fill[facet] (A)--(I)--(H)--(G)--cycle;
						\fill[facet] (I)--(H)--(F)--cycle;
						\fill[facet] (B)--(F)--(H)--(G)--cycle;
						% Hidden edges
						\draw[back] (A)--(B);
						\draw[back] (B)--(F);
						\draw[back] (B)--(G);
						
						% Visible bottom edges
						\draw[edge] (A)--(I);
			\draw[edge] (G)--(H);
			\draw[edge] (H)--(I);	
			\draw[edge] (H)--(F);		
			\draw[edge] (F)--(I);			
						% Side edges
						\draw[edge] (A)--(G);

					\end{tikzpicture}
				};
				
				% 2
				%			\node at (-5.5, -1.3) {\textbf{3}};
				
				\node (123) at (3, 1.4) {
					\begin{tikzpicture}[
						x={(0.9cm,-0.20cm)},
						y={(0.55cm,0.30cm)},
						z={(0cm,0.90cm)},
						scale=0.65,
						edge/.style={thick, draw=blue!70},
						back/.style={thick, draw=blue!50, dashed},
						facet/.style={fill=blue!15, opacity=0.25}
						]
						
						% Bottom vertices: z=-1
						\coordinate (A) at (-2,-2,-1);
						\coordinate (B) at (-2, 1,-1);
						\coordinate (C) at ( 1, 1,-1);
						\coordinate (D) at ( 1,-2,-1);
						
						% Top vertices: z=1
				
						\coordinate (G) at (1,1,2);
			
						% Facets
						% z=-1
						\fill[facet] (A)--(B)--(C)--(D)--cycle;

						% x=1
						\fill[facet] (D)--(C)--(G)--cycle;
						
						% y=1
						\fill[facet] (B)--(C)--(G)--cycle;
						
						% z-x=1
						\fill[facet] (A)--(B)--(G)--cycle;
						
						% z-y=1
						\fill[facet] (A)--(D)--(G)--cycle;
						
						% Hidden edges
						\draw[back] (A)--(B);
						\draw[back] (B)--(C);
						\draw[back] (B)--(G);
						
						% Visible bottom edges
						\draw[edge] (A)--(D);
						\draw[edge] (D)--(C);

						% Side edges
						\draw[edge] (A)--(G);
						\draw[edge] (C)--(G);
						\draw[edge] (D)--(G);

					\end{tikzpicture}
				};
				\draw[->] (23)--(123);
				
				\draw[->] (12)--(123);
				
				\draw[->] (2)--(23);
				\draw[->] (2)--(12);
				
				\node[below= 0cm of 123] {$\{2\}$};
				\node[below= 0cm of 23] {$\{2,3\}$};
				\node[below= 0cm of 12] {$\{1,2\}$};
				\node[below= 0cm of 2] {$\{1,2,3\}$};
				
			\end{tikzpicture}

		\caption{The polytopes associated with
			$I$ for $w=s_1s_3s_2$. The arrows indicate the direction of the induced toric morphisms.}
		\label{fig:smoothness-refinement-example}
	\end{figure}
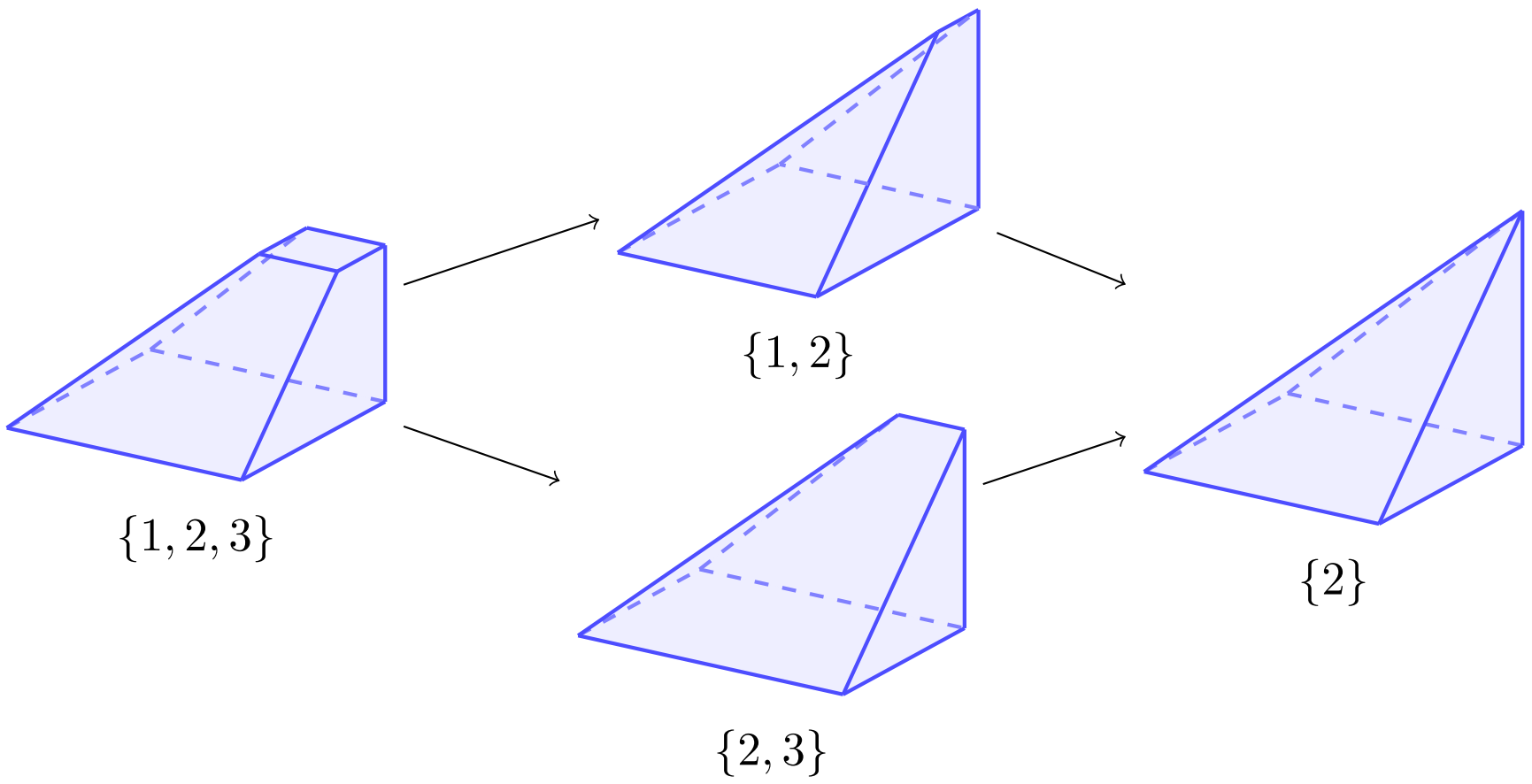
	
We now describe these refinements more explicitly.
First, let $I=\{1,2\}$ and $h=3$, so that
$I'=I\cup\{3\}=[3]$. In this case,
\[
U_I
=
[3]\setminus(I\cup V_2^-)
=
[3]\setminus\{1,2\}
=
\{3\},
\qquad
\Omega_I
=
[3]\setminus\tau(U_I)
=
[3]\setminus\{2\}
=
\{1,3\}.
\]
Since $\tau(3)=2$ and
$\tau^{-1}(2)\cap U_I=\{1,3\}\cap\{3\}=\{3\}=\{h\}$,
Theorem~\ref{thm:parabolic-enlargement} shows that the new ray
generated by $\mathbf v_2$ appears.
Since $3\in\Omega_I$, the path has length zero. Thus
$\mathbf v_2=\mathbf w_3+\mathbf v_3$, and the fan for $I'=[3]$
is obtained from that for $I=\{1,2\}$ by the star subdivision
at $\Cone(\mathbf w_3,\mathbf v_3)$. On the polytope side,
this amounts to truncating the edge where the facets indexed
by $\mathbf w_3$ and $\mathbf v_3$ meet. The new facet is
indexed by $\mathbf v_2$.

Similarly, for $I=\{2,3\}$ and $h=1$, the identity
$\mathbf v_2=\mathbf w_1+\mathbf v_1$ gives the star subdivision
at $\Cone(\mathbf w_1,\mathbf v_1)$.

Finally, for $I=\{2\}$ we have $U_I=\Omega_I=\{1,3\}$ and
$\tau(1)=\tau(3)=2$. Thus adding either $1$ or $3$ to $I$
refines the fan without introducing a new ray.
\end{example}

%%%%%
\section{Smooth toric Schubert varieties and generalized Bott manifolds}
\label{sec_generalized_Bott}
We assume throughout this section that
$w\in W^{P_I}$ is a Coxeter element and that $X_w^I$ is smooth 
except in Proposition~\ref{prop:known-generalized-bott-structure}
and its proof. 
Write $\Sigma_w^I$ for its fan. We describe the primitive
collections and the coordinates of the primitive ray generators
in terms of $\mathcal G_w$.

The \emph{parabolic forest} $\mathcal H_w^I$ is obtained from
$\mathcal G_w$ by deleting every arrow whose head belongs to $I$.
By Corollary~\ref{smoothness criterion explicit}, every
$a\in[n]\setminus I$ has the unique in-neighbor $\tau(a)$, so
\[
E(\mathcal H_w^I)
=\{\tau(a)\to a\mid a\in[n]\setminus I\}.
\]
Let $\mathscr C_w^I$ be the set of connected components of
$\mathcal H_w^I$.

\begin{lemma}\label{lem:smooth-omission-blocks}
	Every component of $\mathcal H_w^I$ is a directed path
	\[
	C:c_0\to c_1\to\cdots\to c_r,
	\]
	where $c_0\in I$ and $c_1,\ldots,c_r\notin I$.
	For each such component, define
	\[
	\mathcal P_C
	=\{\mathbf w_{c_0},\ldots,\mathbf w_{c_r},\mathbf v_{c_r}\}.
	\]
	The sets $\mathcal P_C$ form a partition of $\Prim(\Sigma_w^I)$.
	Choosing one vector from each $\mathcal P_C$ and taking the cone
	generated by the remaining vectors gives a bijection between
	such choices and the maximal cones of $\Sigma_w^I$.
\end{lemma}
\begin{proof}
	Corollary~\ref{smoothness criterion explicit} gives
	$[n]\setminus I\subset V^-_1$ and injectivity of
	$\tau$ on $[n]\setminus I$.
	Thus every vertex of $\mathcal H_w^I$ has in-degree and out-degree
	at most one. Since the graph is acyclic, its components are
	directed paths. Their initial vertices lie in $I$, because these
	are exactly the vertices with no incoming edge.
	
	The terminal vertices are precisely
	$\Omega_I=[n]\setminus\tau([n]\setminus I)$.
	By Proposition~\ref{union of primary generators}, the primitive
	ray generators of $\Sigma_w^I$ are precisely the vectors listed
	in the statement. 
	The vectors are distinct by Theorem~\ref{ray vector B}, and
	the components have disjoint vertex sets.
	
	By Corollary~\ref{cor_WPI_condition}, $w_A\in W^{P_I}$ exactly
	when $A\cap C$ is an initial segment of each component $C$.
	Indeed, if $c_j\in A$ for $j>0$, its unique in-neighbor
	$c_{j-1}$ must also belong to $A$, and this condition also
	suffices. The initial segments may be chosen independently.
	
	Fix $C$ and write $A\cap C=\{c_0,\ldots,c_{k-1}\}$, where
	$0\leq k\leq r+1$ and the set is empty when $k=0$.
	If $k\leq r$, then
	\[
	M_A\cap C=\{c_{k+1},\ldots,c_r\},\qquad
	\tau(M_A\cap C)=\{c_k,\ldots,c_{r-1}\},
	\]
	with empty index ranges interpreted as empty sets.
Since each arrow $\tau(a)\to a$ with $a\in M_A$ lies in
$\mathcal H_w^I$, we have $N_A\cap C=\tau(M_A\cap C)$.
By Theorem~\ref{thm:direct-primary-rays}, the only vector in
$\mathcal P_C$ missing from $\Prim(C_{w_A}^I)$ is $\mathbf w_{c_k}$
if $k\leq r$ and $\mathbf v_{c_r}$ if $k=r+1$.
Thus the $r+2$ initial segments give all $r+2$ possible omissions.	
\end{proof}

A \emph{primitive collection} is a minimal set of
primitive ray generators not contained in a cone of the fan.

\begin{theorem}\label{generalized Bott structure in smooth case}
	The primitive collections of $\Sigma_w^I$ are precisely the sets
	$\mathcal P_C$ for $C\in\mathscr C_w^I$.
	A moment polytope of $X_w^I$ is combinatorially equivalent to
	\[
	\prod_{C\in\mathscr C_w^I}\Delta^{|C|}.
	\]
\end{theorem}

\begin{proof}
	By Lemma~\ref{lem:smooth-omission-blocks}, a set of primitive ray
	generators is contained in a cone of $\Sigma_w^I$ if and only if
	it omits at least one element of each $\mathcal P_C$.
	Thus the minimal sets not contained in any cone are precisely
	the sets $\mathcal P_C$.
	
	It also follows that the underlying simplicial complex of $\Sigma_w^I$
	is the join of the boundaries of the simplices on the vertex sets
	$\mathcal P_C$. Since $|\mathcal P_C|=|C|+1$, this is the underlying
	simplicial complex of the normal fan of the displayed product.
	The claimed combinatorial equivalence follows.
\end{proof}

A \emph{generalized Bott tower} is a sequence
\[
B_r\to  B_{r-1}\to \cdots
\to  B_0=\{\mathrm{pt}\}
\]
in which each $B_j$ is the projectivization of a direct sum of
algebraic line bundles on $B_{j-1}$.
The manifold $B_j$ is called a \emph{$j$-stage generalized	Bott manifold} (or simply a \emph{generalized Bott manifold}).

\begin{proposition}\label{prop:known-generalized-bott-structure}
	Every smooth toric Schubert variety of type~$\dyn A$
	is a generalized Bott manifold.
\end{proposition}
\begin{proof}
	Let $X_w^I$ be a smooth toric Schubert variety. If $w=e$, it is the point $B_0$.
	Otherwise, Proposition~\ref{prop_product} expresses $X_w^I$ as a
	product of smooth toric Schubert varieties indexed by Coxeter 
	elements. A singleton component gives $\mathbb P^1$, whose fan
	has just one primitive collection. For every other component,
	Theorem~\ref{generalized Bott structure in smooth case} and
	Lemma~\ref{lem:smooth-omission-blocks} show that the primitive
	collections of the corresponding fan are pairwise disjoint.
	
	A set of rays in a product fan is contained in a cone exactly when
	its rays from each factor are contained in a cone of that factor.
	Thus every primitive collection of the product comes from one factor,
	and the primitive collections of the product are again pairwise
	disjoint. Batyrev's criterion \cite[Corollary~4.4]{Bat91}
	now implies that $X_w^I$ is a generalized Bott manifold.
\end{proof}

For a primitive collection $\mathcal P$ in a smooth complete fan, let
$\sigma$ be the unique cone whose relative interior contains
$\sum_{\mathbf u\in\mathcal P}\mathbf u$.
The \emph{primitive relation} of $\mathcal P$ expresses this sum as a
linear combination of the primitive ray generators of $\sigma$ with
positive integer coefficients \cite[\S6.4]{CLS11}. When the sum is
zero, $\sigma$ is the zero cone and the sum on the right is empty.

\begin{corollary} 
	\label{cor:primitive-collections-relations}
	Let $C\in\mathscr C_w^I$ be the path $c_0\to\cdots\to c_r$.
	For each arrow $b\to c_0$ in $\mathcal G_w$, let
	\[
	b=d_{b,0}\to d_{b,1}\to\cdots\to d_{b,s_b}
	\]
	be the directed path in $\mathcal H_w^I$ from $b$ to the
	terminal vertex of its component.
	Then the primitive relation associated with $\mathcal P_C$ is
	\begin{equation}\label{eq:primitive-relation-block}
		\mathbf w_{c_0}+\cdots+\mathbf w_{c_r}+\mathbf v_{c_r}
		=\sum_{b\to c_0}
		\left(
		\sum_{j=1}^{s_b}\mathbf w_{d_{b,j}}
		+\mathbf v_{d_{b,s_b}}
		\right).
	\end{equation}
	The outer sum is zero if $c_0$ is a source of $\mathcal G_w$.
	If $s_b=0$, the corresponding summand is $\mathbf v_b$.
\end{corollary}
\begin{proof}
By Lemma~\ref{lem:path-sum-identities} and
Proposition~\ref{relation of wi vi}, the left-hand side of
\eqref{eq:primitive-relation-block} is
\[
\mathbf w_{c_0}+\mathbf v_{c_0}=\sum_{b\to c_0}\mathbf v_b.
\]
Applying the same lemma to the path from each $b$ to $d_{b,s_b}$
gives the right-hand side of \eqref{eq:primitive-relation-block}.

The arrows $b\to c_0$ were deleted when forming $\mathcal H_w^I$.
Since the underlying graph of $\mathcal G_w$ is a path, the vertices
$b$ lie in distinct components of $\mathcal H_w^I$, all different
from $C$. For each $b$, the corresponding summand uses a proper
subset of the primitive collection of its component, since it omits
$\mathbf w_b$. Hence all the vectors on the right are distinct.
By Lemma~\ref{lem:smooth-omission-blocks}, they span a cone of
$\Sigma_w^I$, and their sum lies in its relative interior.
When there is no arrow into $c_0$ in $\mathcal G_w$, this cone is
the zero cone. Thus \eqref{eq:primitive-relation-block} is the
primitive relation of $\mathcal P_C$.
\end{proof}

%%%%% 
%\subsection{Reduced characteristic matrices}
Lemma~\ref{lem:path-sum-identities} also gives the coordinates
of the primitive ray generators in the basis
$\mathbf w_1,\ldots,\mathbf w_n$. 
We call the matrix whose columns are the primitive ray generators, 
written in a fixed lattice basis, the characteristic matrix of the fan.

\begin{corollary}\label{reduced characteristic matrix}
	Write $\Omega_I=\{j_1<\cdots<j_m\}$.
	In the ordered lattice basis $\mathbf w_1,\ldots,\mathbf w_n$,
	the primitive ray generators $\mathbf w_1,\ldots,\mathbf w_n,\mathbf v_{j_1},\ldots,\mathbf v_{j_m}$
	form the columns of the characteristic matrix
	\[
	\left[I_n\ \middle|\ Z\right],
	\qquad
	Z_{bt}=
	\begin{cases}
		-1,&b\in P_w(j_t),\\
		0,&b\notin P_w(j_t),
	\end{cases}
	\quad
	1\leq b\leq n,\quad 1\leq t\leq m.
	\]
	See~\eqref{eq_Pw} for the definition of $P_w(j)$.
\end{corollary}
\begin{proof}
	By Proposition~\ref{union of primary generators}, the union of the $\mathcal P_C$ is $\Prim(\Sigma_w^I)$. 
Theorem~\ref{ray vector B} shows that
$\mathbf w_1,\ldots,\mathbf w_n$ form a lattice basis.
The columns of $Z$ follow from the identity
\[
\mathbf v_{j_t}=-\sum_{b\in P_w(j_t)}\mathbf w_b
\]
in Lemma~\ref{lem:path-sum-identities}.
\end{proof}

\begin{example}
	Let $I=\{3,4,5,6\}$ and	$w=s_1s_2s_5s_4s_3s_7s_6\in\mathfrak S_8$
	with
	\[
	\mathcal G_w:\qquad
	1\leftarrow2\leftarrow3\to4\to5
	\leftarrow6\to7.
	\]
	The sources are $3$ and $6$, and the only vertex of in-degree
	two is $5$. Corollary~\ref{smoothness criterion explicit}
	shows that $X_w^I$ is smooth.
	The components of $\mathcal H_w^I$ are
	\[
	3\to2\to1,\qquad \{4\},\qquad \{5\},\qquad 6\to7.
	\]
	Their sizes are $3,1,1,2$. Hence a moment polytope of $X_w^I$ is
	combinatorially equivalent to
	$\Delta^3\times\Delta^1\times\Delta^1\times\Delta^2$.
	In the same order, the four components give the primitive relations 
	\[
	\begin{aligned}
		\mathbf w_3+\mathbf w_2+\mathbf w_1+\mathbf v_1
		&=0,\\
		\mathbf w_4+\mathbf v_4
		&=\mathbf w_2+\mathbf w_1+\mathbf v_1,\\
		\mathbf w_5+\mathbf v_5
		&=\mathbf v_4+\mathbf w_7+\mathbf v_7,\\
		\mathbf w_6+\mathbf w_7+\mathbf v_7
		&=0.
	\end{aligned}
	\]
	
	The terminal vertices form the set $\Omega_I=\{1,4,5,7\}$. We have
	\[
		P_w(1)=\{1,2,3\}, 
		P_w(4)=\{3,4\},
		P_w(5)=\{3,4,5,6\},
		P_w(7)=\{6,7\}.
	\]
	By Corollary~\ref{reduced characteristic matrix},
	the coordinates
	of $\mathbf v_1,\mathbf v_4,\mathbf v_5,\mathbf v_7$ in the basis
	$\mathbf w_1,\ldots,\mathbf w_7$ are the columns of
	\[
	Z=
	\begin{bmatrix}
		-1& 0& 0& 0\\
		-1& 0& 0& 0\\
		-1&-1&-1& 0\\
		0&-1&-1& 0\\
		0& 0&-1& 0\\
		0& 0&-1&-1\\
		0& 0& 0&-1
	\end{bmatrix}.
	\]
\end{example}

%\bibliographystyle{alpha}
%\bibliography{ref}

\end{document}